\documentclass[reqno]{amsart}
\usepackage[english]{babel}
\usepackage{amssymb,cite}
\usepackage{enumerate}
\usepackage[T1]{fontenc}
\usepackage{lmodern}

\makeatletter
\let\original@bibitem\@bibitem
\renewcommand{\@bibitem}[1]{\par\setlength{\itemsep}{4pt plus 1.2pt minus .5pt}\original@bibitem{#1}}
\makeatother

\newcommand{\T}{\mathbb{T}}
\newcommand{\Z}{\mathbb{Z}}
\DeclareMathOperator{\Tr}{Tr}
\DeclareMathOperator{\essinf}{ess\,inf}
\usepackage[a4paper,margin=1in]{geometry}
\newtheorem{theorem}{Theorem}[section]
\newtheorem{proposition}[theorem]{Proposition}
\newtheorem{lemma}[theorem]{Lemma}
\newtheorem{corollary}[theorem]{Corollary}
\newtheorem*{introA}{Theorem A}
\newtheorem*{introB}{Theorem B}
\newtheorem*{introC}{Theorem C}
\newtheorem*{introD}{Theorem D}
\newtheorem{mainthmA}{Theorem}
\newtheorem{mainthmB}{Theorem}
\newtheorem{mainthmC}{Theorem}
\newtheorem{mainthmD}{Theorem}

\theoremstyle{definition}
\newtheorem{definition}[theorem]{Definition}
\newtheorem{example}[theorem]{Example}
\theoremstyle{remark}
\newtheorem*{remark}{Remark}
\numberwithin{equation}{section}

\newcommand{\RE}{\mbox{$\mathbb{R}$}}
\newcommand{\C}{\mbox{$\mathbb{C}$}}
\newcommand{\N}{\mbox{$\mathbb{N}$}}

\newcommand{\PSH}[1]{\mbox{$\mathcal{PSH}(#1)$}}
\newcommand{\A}{\mbox{$\mathcal{A}$}}

\begin{document}

\title{State Determinants, Compressions and Toeplitz Operators}

\author{Per \AA hag}\address{Department of Mathematics and Mathematical Statistics\\ Ume\aa \ University\\SE-901~87 Ume\aa \\ Sweden}\email{per.ahag@umu.se}

\author{Rafa\l\ Czy{\.z}}\address{Faculty of Mathematics and Computer Science, Jagiellonian University,\newline \L{}ojasiewicza 6, 30-348 Krak\'ow, Poland}
\email{rafal.czyz@im.uj.edu.pl}

\author{Antti Per\"{a}l\"{a}}
\address{Department of Mathematics and Mathematical Statistics\\ Ume\aa \ University\\ SE-901 87 Ume\aa \\ Sweden}
\email{antti.perala@umu.se}

\author{Jani Virtanen}
\address{University of Eastern Finland, Department of Physics and Mathematics, 80100 Joensuu, Finland. University of Reading, Reading, UK. University of Helsinki, Helsinki, Finland}
\email{jani.virtanen@uef.fi, j.a.virtanen@reading.ac.uk, and jani.virtanen@helsinki.fi}



\begin{abstract}
Does it matter whether one takes the logarithm of a bounded positive
operator before or after compression to a finite-dimensional subspace?
Exponentiating the normalized trace, with regularization when needed,
gives a state determinant in the first case and the normalized
determinant of the compression in the second. We prove that their
infima over subspaces of any fixed finite dimension agree. If zero
belongs to the continuous spectrum, the common infimum is zero and
only the state determinant attains it.
For a nonzero positive Toeplitz operator on the Hardy space, the state
determinant on the span of the first $n$ monomials is positive even
when the symbol vanishes on a set of positive measure. This leads to a characterization of the classical Dirichlet space in terms of the positivity of two Toeplitz state determinants. If the logarithm
of the symbol is integrable, we compare the logarithm of the Toeplitz
determinant of order $n$ with $n$ times the logarithm of this state
determinant. Taking the logarithm before compression preserves the
linear term in the strong Szeg\H{o} formula and halves the constant
term whenever it is finite.
\end{abstract}

\maketitle

\newcommand{\MainA}{Let $A$ be a bounded positive operator on a complex Hilbert space $H$
and let $n$ be an integer with $1\le n\le\dim H$. For every orthogonal
projection $P$ of rank $n$,
\[
 \Gamma_n(A):=\inf_{\operatorname{rank}Q=n}\Delta_{Q/n}(A)
 \le \Delta_{P/n}(A)\le(\det A_P)^{1/n},
\]
where $Q$ ranges over orthogonal projections. If $A_P$ is positive
definite, equality on the right holds if and only if $AP=PA$. Moreover,
\[
 \Gamma_n(A)=\inf_{\operatorname{rank}Q=n}(\det A_Q)^{1/n}.
\]
If $A$ is not invertible, both infima are zero. In this case
$\Delta_{P/n}(A)$ always attains its infimum, whereas
$(\det A_P)^{1/n}$ attains its infimum if and only if $\ker A\ne\{0\}$.

If $A$ is invertible, let $E_A$ be its projection-valued spectral measure and put
\[
 a_n=\inf\{t\ge0:\operatorname{rank}E_A([0,t])\ge n\}.
\]
The two infima have the same minimizing projections. These are
precisely the orthogonal projections $P$ of rank $n$ satisfying
\[
 E_A([0,a_n))\le P\le E_A([0,a_n]).
\]
Such a projection exists if and only if
$\operatorname{rank}E_A([0,a_n])\ge n$.
For invertible $A$ on an infinite-dimensional space the sequence
$\Gamma_n(A)$ is nondecreasing and
\[
 \lim_{n\to\infty}\Gamma_n(A)=\inf\sigma_{\mathrm{ess}}(A).
\]}
\newcommand{\MainB}{Let $f\in L^\infty(\T)$ be nonnegative and suppose that $m(\{f>0\})>0$.
Then $\Gamma_n(T(f))=\essinf_{\T}f$ for every $n\ge1$.
For every analytic polynomial $p$ of norm one, $\Delta_p(T(f))>0$.
The sequence $\bigl(\Delta_{P_n/n}(T(f))\bigr)_{n\ge1}$ is nonincreasing and
\[
 \lim_{n\to\infty}\Delta_{P_n/n}(T(f))=e^{\ell(f)},
 \qquad e^{-\infty}=0.
\]
Each term is positive, even when the limit is zero.
If $f$ is not constant almost everywhere, then
\[
 n\ell(f)< C_n(f)<\tfrac12\log D_{2n}(f),\qquad n\ge1.
\]
For positive constant symbols both inequalities become equalities.
If $\ell(f)>-\infty$, the factor $1/2$ in
\[
 C_n(f)-n\ell(f)\le\tfrac12\bigl(\log D_{2n}(f)-2n\ell(f)\bigr)
\]
is best possible for each $n\ge1$, even for smooth strictly
positive symbols.}
\newcommand{\MainC}{Let $0\le f\in L^\infty(\T)$ and $V=\log f\in L^1(\T)$. Then
\[
 \lim_{n\to\infty}\bigl(C_n(f)-nV_0\bigr)
 =\lim_{n\to\infty}\bigl(\log D_n(f)-C_n(f)\bigr)
 =\frac12\sum_{k=1}^\infty k|V_k|^2.
\]
If the series diverges, both limits are $+\infty$.}

\newcommand{\MainD}{Let $E_1,E_2\subset\T$ be disjoint compact sets of positive measure. For a density operator $\rho$ on $H^2(\T)$ the following are equivalent:
\begin{enumerate}[\upshape(i)]
\item $\sum_{j=0}^\infty(j+1)\langle\rho e_j,e_j\rangle<\infty$.
\item $\Delta_\rho(T(f))>0$ for every nonzero nonnegative $f\in L^\infty(\T)$.
\item $\Delta_\rho(T(\chi_{E_i}))>0$ for $i=1,2$.
\end{enumerate}
If $\rho$ is the orthogonal projection onto the span of a unit vector $p(z)=\sum_{j=0}^\infty c_jz^j$, then \textup{(i)} means precisely that $p$ belongs to the Dirichlet space $\mathcal D$, that is,
$$
    \|p\|_{\mathcal D}^2=\sum_{j=0}^\infty(j+1)|c_j|^2<\infty.
$$
Finally, the characterization of $\mathcal D$ in terms of two Toeplitz state determinants is optimal in the sense that no single
nonzero bounded nonnegative symbol suffices.}

\section{Introduction}

Let $A$ be a bounded positive operator on a nonzero complex Hilbert space
$H$. If $A$ is one-to-one but not invertible, every compression of $A$ to
a finite-dimensional subspace is positive definite. Yet there is a unit
vector $x$ for which
\[
 \langle Ax,x\rangle>0,\qquad
 \lim_{\varepsilon\to0^+}\langle\log(A+\varepsilon I)x,x\rangle=-\infty
\]
by \cite[remark following Proposition~2.3]{AhagCzyzPeralaVirtanen2026}.
We recall the construction in the proof of Proposition~\ref{prop 4.4}.
Compressing $A$ to the span of $x$ gives the positive scalar
$\langle Ax,x\rangle$. If we first take the logarithm of $A+\varepsilon I$,
compress to the same subspace and exponentiate, the resulting scalar
tends to zero as $\varepsilon$ tends to zero.

If we take the infimum over all subspaces of a given finite dimension,
does the order of the two operations still matter?

Fuglede and Kadison \cite{FK52} defined their determinant using a trace.
When $H$ is infinite-dimensional, $\mathcal B(H)$ has no tracial state.
For a positive invertible operator $A$ and a unit vector $x$, Fujii and
Seo introduced
\[
 \Delta_x(A)=\exp\langle(\log A)x,x\rangle
\]
as a continuous weighted geometric mean of the spectrum \cite{FS}.
They observed that the GNS representation extends this definition to
arbitrary states \cite[p.~153]{FS}. Hiramatsu and Seo \cite{HS22} studied
the resulting determinant for positive invertible elements of a
$C^*$-algebra with unity. For a positive element $a$ of such an algebra
and a state $\omega$, we use the same regularization as for vector
states in \cite[Section~2]{AhagCzyzPeralaVirtanen2026} and put
\[
 \Delta_\omega(a)=\lim_{\varepsilon\to 0^+}
 \exp\bigl(\omega(\log(a+\varepsilon1))\bigr).
\]
For a density operator $\rho$ on $H$, let $\Delta_\rho$ denote the determinant associated with the state $B\mapsto\Tr(\rho B)$. In particular, for an orthogonal projection $P$ of rank $n\ge1$, $\Delta_{P/n}$ corresponds to the state $B\mapsto n^{-1}\Tr(PBP)$. Write $A_P=PAP|_{PH}$. The normalized determinant of the compression is $(\det A_P)^{1/n}$.

\begin{introA}
\MainA
\end{introA}

The limit formula can fail when $A$ is not invertible. Indeed, if $P$ is
an orthogonal projection of rank one on an infinite-dimensional space,
then $\sigma_{\mathrm{ess}}(I-P)=\{1\}$, whereas $\Gamma_n(I-P)=0$
for every $n$.

Can the vector $x$ in the opening paragraph be an analytic polynomial
when $A$ is a Toeplitz operator on the Hardy space $H^2(\T)$?
Consider
\[
 A=T(|1-z|^2)=(I-S)^*(I-S),\qquad (Sg)(z)=zg(z).
\]
Since $(1-z)g=0$ implies $g=0$, the operator $A$ is one-to-one.
The polynomials $g_N=N^{-1/2}(1+z+\cdots+z^{N-1})$ have norm one in
$H^2(\T)$ and satisfy
\[
 \langle Ag_N,g_N\rangle=\frac{\|1-z^N\|^2}{N}=\frac2N.
\]
Hence $A$ is not invertible. The analytic polynomials are dense in
$H^2(\T)$, yet no analytic polynomial of norm one can serve as $x$.

Let $P_n$ be the orthogonal projection onto the span of $e_0, e_1,\ldots, e_{n-1}$ in $H^2(\T)$, where $e_k(z)=e^k$, 
and let $T_n(f)$ be the compression
of $T(f)$ to this subspace. Denote by $m$ normalized Lebesgue measure
on $\T$. For a nonnegative $f\in L^\infty(\T)$ with $m(\{f>0\})>0$, put
\[
 \ell(f)=\int_{\T}\log f\,dm,\qquad
 C_n(f)=n\log\Delta_{P_n/n}(T(f)),\qquad D_n(f)=\det T_n(f),
\]
where $\log 0=-\infty$. For a unit vector $p\in H^2(\T)$, we write $\Delta_p$ for the
determinant associated with the vector state $B\mapsto\langle Bp,p\rangle$.
How do $\Delta_{P_n/n}(T(f))$ and $D_n(f)^{1/n}$ compare with the
common infimum in Theorem~\ref{main:A}?

\begin{introB}
\MainB
\end{introB}

By Theorems~\ref{main:A} and~\ref{main:B},
$\essinf_{\T}f\le\Delta_{P_n/n}(T(f))\le D_n(f)^{1/n}$.
Even when $f$ vanishes on a set of positive measure, the logarithmic
moment of the scalar spectral measure of $T(f)$ at each monomial
is finite.
We prove this by estimating the diagonal entries of $(T(f)+tI)^{-1}$
for small $t>0$. The same estimate gives one implication in the characterization of the Dirichlet space in Theorem~\ref{main:D}.
The order $2n$ in Theorem~\ref{main:B} comes from
the symmetry of the diagonal of $\log T_{2n}(f)$ under reversal.
The first $n$ diagonal entries and the last $n$ therefore have the
same sum.

For $f(z)=|1-z|^2$, the common infimum is zero. By Theorem~\ref{main:A},
some rank-$n$ projection $P$ satisfies $\Delta_{P/n}(T(f))=0$,
whereas $\Delta_{P_n/n}(T(f))$ decreases to one. In fact,
\[
 \Gamma_n(T(f))=0,\qquad C_n(f)=\frac12\sum_{k=1}^n\frac1k,\qquad
 D_n(f)=n+1.
\]
Thus taking the logarithm before compression halves the coefficient
of $\log n$, from $1$ in $\log D_n(f)$ to $1/2$ in $C_n(f)$.
Since $\ell(f)=0$ and $\lim_{n\to\infty} C_n(f)/\log D_{2n}(f)=1/2$,
no smaller factor works for all $n$. For each fixed $n$, the same
quotient tends to $1/2$ for $f(z)=|1-rz|^2$ as $r\to0^+$.

Assume now that $V=\log f\in L^1(\T)$ and write
$V_k=\int_{\T}V(z)\overline z^{\,k}\,dm(z)$, $k\in\Z$. Thus $V_0=\ell(f)$.
Theorem~\ref{main:B} and the first Szeg\H{o} limit theorem show that both
$\Delta_{P_n/n}(T(f))$ and $D_n(f)^{1/n}$ tend to $e^{V_0}$.
To compare their rates of convergence, write
\[
 \log D_n(f)-nV_0
 =\bigl(C_n(f)-nV_0\bigr)+\bigl(\log D_n(f)-C_n(f)\bigr).
\]
Both terms on the right are nonnegative. For $f(z)=|1-z|^2$ each grows
like $\tfrac12\log n$. Do the two terms have the same limit, finite or
infinite, for every bounded nonnegative symbol with integrable logarithm?

\begin{introC}
\MainC
\end{introC}

To prove the first limit we factor $T(f)+tI$ for $t>0$ and obtain
an integral formula for $C_n(f)-nV_0$ for each $n$.
If the Fourier coefficients of $f$ satisfy $\sum_{k\ge1}k|f_k|^2<\infty$,
the first limit also follows by applying Widom's trace formula
\cite[Theorem~1(a)]{Widom} to $f+t$ and letting $t\to0^+$
(see the remark following the proof of Theorem~\ref{main:C}).

If $\sum_{k\ge1} k|V_k|^2<\infty$, the second limit follows
from Ibragimov's sharp form of the strong Szeg\H{o} limit theorem
\cite[Theorem~1.1]{SimonStrong}. If the series diverges, we use the
symmetry of the diagonal of $\log T_n(f)$ under reversal to estimate
the contribution of the last $k$ diagonal entries. We let $n$ tend to
infinity with $k$ fixed and then let $k$ tend to infinity.

The following result shows a surprising connection to the classical Dirichlet space $\mathcal D$ in terms of Toeplitz state determinants---it turns out that $\mathcal D$ can be characterized via two Toeplitz operators whose symbols are characteristic functions of any two disjoint closed arcs of positive length. We state the result for arbitrary normal states.

\begin{introD}
\MainD
\end{introD}

Fujii and Seo \cite[p.~155, before Corollary~8]{FS} asked whether
$\Delta_x(A+B)\ge\Delta_x(A)+\Delta_x(B)$ holds when $A$ and $B$
do not commute. For positive invertible operators this follows from
their logarithmic concavity inequality \cite[Theorem~6]{FS} and
homogeneity. In Section~\ref{sec:properties} we prove the inequality
on the full positive cone and characterize equality for an arbitrary
state.

In Section~\ref{sec:collapse} we show that the infimum of
$\Delta_\omega(a)$ over all states on a $C^*$-algebra with unity is
$\inf\sigma(a)$ and apply this formula to quotient algebras.
In Theorem~\ref{main:A} all nonzero eigenvalues of the density
operator are $1/n$. For prescribed weights we determine
the infimum over finite-rank states and, in the matrix case, both
extrema.

We prove Theorem~\ref{main:A} in Section~\ref{sec:orbits}
and Theorems~\ref{main:B},~\ref{main:C}, and~\ref{main:D} in Section~\ref{Toeplitz}.
In Section~\ref{sec:levi} we return to $T(|1-z|^2)$. It is the Levi
operator of
\[
 q(g)=\|(1-z)g\|_{H^2}^2
\]
at every point of $H^2(\T)$. Since $T(|1-z|^2)$ is one-to-one, the
restriction of $q$ to every finite-dimensional complex affine subspace
is strictly plurisubharmonic. Yet $q$ is maximal on $H^2(\T)$ by
\cite[Theorem~4.4]{AhagCzyzPeralaVirtanen2026}, since
$\Gamma_1(T(|1-z|^2))=0$ and $0\le q(g)\le4\|g\|^2$.
For this Levi operator, $\Gamma_n(T(|1-z|^2))=0$ for every $n$,
whereas the state determinants for the first $n$ monomials tend to one.

\section{State determinants and spectral measures}\label{sec:states}

Throughout, $\A$ denotes a nonzero complex $C^*$-algebra with
unity $1$. We write $\A_+$ for its cone of positive elements and
$S(\A)$ for its state space. Thus $S(\A)$ consists of the positive
linear functionals $\omega:\A\to\C$ with $\omega(1)=1$.
On a complex Hilbert space $H$, we take the inner product to be
linear in the first variable and conjugate-linear in the second.

For a positive invertible element $a$ and a state $\omega$,
Hiramatsu and Seo considered the normalized determinant
$\exp(\omega(\log a))$. For vector states this is the determinant
of Fujii and Seo, who interpreted it as a continuous weighted
geometric mean of the spectrum \cite{FS,HS22}.
The Toeplitz operators, Levi operators, and images of
positive elements in quotient algebras that occur below need not be
invertible. We therefore extend the definition to all positive elements by
regularization.

We show that $\log\Delta_\omega(a)$ is the logarithmic moment of the
scalar spectral measure of $a$ associated with $\omega$. For a normal state on
$\mathcal B(H)$, we express this moment as a weighted sum of logarithmic
moments for vector states. For inequalities in the invertible case, see
\cite{FIS,HS21,Dra24}.

\begin{definition}\label{def:state_det}
Let $\A$ be a $C^*$-algebra with unity, $a\in\A_+$ and
$\omega\in S(\A)$. We define the \emph{state determinant} of $a$
associated with $\omega$ by
\begin{equation}\label{eq:def_state_det}
\Delta_{\omega}(a):=\lim_{\varepsilon\to 0^+}\exp\!\bigl(\omega(\log(a+\varepsilon 1))\bigr)\in [0,\infty).
\end{equation}
\end{definition}

For vector states on $\mathcal B(H)$, Definition~\ref{def:state_det}
agrees with the regularization in
\cite[Section~2]{AhagCzyzPeralaVirtanen2026}.

To see that the limit in \eqref{eq:def_state_det} exists, note that
$a+\varepsilon 1$ is positive and invertible for $\varepsilon>0$.
Hence $\log(a+\varepsilon 1)$ is self-adjoint and
$\omega(\log(a+\varepsilon 1))$ is real. If
$0<\varepsilon_1<\varepsilon_2$, then
\[
a+\varepsilon_1 1\le a+\varepsilon_2 1.
\]
By operator monotonicity of the logarithm on $(0,\infty)$,
\[
\log(a+\varepsilon_1 1)\le \log(a+\varepsilon_2 1).
\]
Applying the positive functional $\omega$, we obtain
\[
\omega\bigl(\log(a+\varepsilon_1 1)\bigr)
\le
\omega\bigl(\log(a+\varepsilon_2 1)\bigr).
\]
Thus $\varepsilon\mapsto\omega(\log(a+\varepsilon 1))$ is nondecreasing.
For $0<\varepsilon\le 1$ we also have
\[
\omega\bigl(\log(a+\varepsilon 1)\bigr)
\le
\log(\|a+\varepsilon 1\|)
\le
\log(\|a\|+1).
\]
Consequently
\[
\lim_{\varepsilon\to 0^+}\omega\bigl(\log(a+\varepsilon 1)\bigr)
=
\inf_{\varepsilon>0}\omega\bigl(\log(a+\varepsilon 1)\bigr)
\in[-\infty,\infty),
\]
and exponentiating this limit gives $\Delta_\omega(a)\in[0,\infty)$.

If $a$ is invertible, then $\sigma(a)\subseteq [m,\|a\|]$ for some
$m>0$. Since $\log(t+\varepsilon)$ converges uniformly to $\log t$
on this interval, continuous functional calculus gives
\[
\log(a+\varepsilon 1)\longrightarrow \log a
\]
in norm as $\varepsilon\to 0^+$. Therefore
\[
\Delta_{\omega}(a)=\exp\bigl(\omega(\log a)\bigr).
\]

Let $\mathcal M$ be a finite von Neumann algebra with a faithful normal tracial
state $\tau$. For $a\in\mathcal M_+$ the regularization in
Definition~\ref{def:state_det} gives the Fuglede--Kadison determinant
\[
 \Delta_\tau(a)=\lim_{\varepsilon\to0^+}
 \exp\!\bigl(\tau(\log(a+\varepsilon 1))\bigr).
\]
For the definition in a finite factor and its extension to singular
elements, see \cite[pp.~521, 528--529]{FK52}. For finite von Neumann
algebras, see \cite[Section~3, (6)--(7) and the display following (7)]{deLaHarpe13}.
Arveson took the
infimum over $\varepsilon>0$ in the formula above and proved the
Minkowski inequality for traces
\cite[Section~4.3, Corollary~4.3.3(i)]{Arv67}.
For other notions of determinant, see
\cite{deLaHarpeSkandalis,AupetitMouton}. For determinant inequalities
in finite von Neumann algebras, see \cite{Nayak}.

If $H$ is infinite-dimensional, $\mathcal B(H)$ has no tracial state.
Indeed, there are isometries $V_1,V_2$ with orthogonal ranges such that
$V_1V_1^*+V_2V_2^*=I$. A tracial state $\tau$ would satisfy
$\tau(V_jV_j^*)=\tau(V_j^*V_j)=1$ for $j=1,2$, giving $\tau(I)=2$.

For a probability measure $\mu$ on a compact set
$K\subseteq[0,\infty)$, we define
\[
\int_K \log t\,d\mu(t)
:=
M-\int_K (M-\log t)\,d\mu(t)
\in[-\infty,M],
\]
where $\log0=-\infty$ and $M$ is any real upper bound for
$\log t$ on $K$. The value is independent
of $M$. Since $\mu(K)=1$, replacing $M$ by another upper bound $M+c$
adds $c$ to the integral on the right if it is finite and leaves it
infinite otherwise. We also use $e^{-\infty}=0$.

\begin{remark}\label{rem:weighted_log_convention}
To allow for zero eigenvalues, we define the weighted sum of the
logarithms of the eigenvalues by the limit
\[
\lim_{\varepsilon\to 0^+}\sum_{j=1}^{N} s_j\log(\lambda_j+\varepsilon),
\]
where $N\in\N\cup\{\infty\}$, $0\le\lambda_j\le R$ for some finite $R$,
$s_j\ge 0$, and $\sum_{j=1}^{N}s_j=1$. The value may be
$-\infty$. In finite weighted products we omit factors of weight
zero and set $0^\alpha=0$ for $\alpha>0$. With these conventions the
product is the exponential of the preceding limit.
\end{remark}

More generally, let $N\in \N\cup\{\infty\}$, $s_j\ge0$,
$\sum_{j=1}^Ns_j=1$, and $\beta_j\in[-\infty,M]$ for some
$M\in\RE$. We put
\[
\sum_{j=1}^{N}s_j\beta_j
:=
M-\sum_{j=1}^{N}s_j(M-\beta_j)\in[-\infty,M].
\]
We use the convention $0\cdot\infty=0$ so that a term of weight zero
contributes nothing even if $\beta_j=-\infty$. The terms
$s_j(M-\beta_j)$ are nonnegative, and the value of the sum on the
left is independent of $M$ since $\sum_j s_j=1$.

\begin{proposition}\label{prop:spectral_measure}
Let $\A$ be a $C^*$-algebra with unity, $a\in\A_+$ and
$\omega\in S(\A)$. There is a unique Borel probability measure
$\mu^a_{\omega}$ on $\sigma(a)$ such that
\begin{equation}\label{eq:state_measure_rep}
\omega(f(a))=\int_{\sigma(a)} f(t)\,d\mu^a_{\omega}(t)
\end{equation}
for every continuous function $f$ on $\sigma(a)$. Moreover,
\begin{equation}\label{eq:state_measure_log}
\log \Delta_{\omega}(a)=\int_{\sigma(a)} \log t\,d\mu^a_{\omega}(t)\in [-\infty,\infty),
\end{equation}
where $\log\Delta_\omega(a)$ is understood as $-\infty$ when $\Delta_\omega(a)=0$.
\end{proposition}

\begin{proof}
Let $C^*(a,1)$ denote the $C^*$-subalgebra of $\A$ generated
by $a$ together with the unity $1$ of $\A$. By continuous functional calculus, the map
\[
C(\sigma(a))\ni f\longmapsto f(a)\in C^*(a,1)
\]
is a $*$-isomorphism that maps the constant function $1$ to the unity of $\A$. Hence
\[
\widetilde\omega(f):=\omega(f(a)),\qquad f\in C(\sigma(a)),
\]
defines a state on $C(\sigma(a))$. The Riesz representation theorem gives a unique Borel probability measure $\mu^a_{\omega}$ satisfying \eqref{eq:state_measure_rep}.

Let $\varepsilon_n:=1/n$. Since $t\mapsto\log(t+\varepsilon_n)$ is continuous on $\sigma(a)$, \eqref{eq:state_measure_rep} gives
\[
\omega\bigl(\log(a+\varepsilon_n 1)\bigr)
=
\int_{\sigma(a)}\log(t+\varepsilon_n)\,d\mu^a_{\omega}(t).
\]
Set
\[
M_a:=\log(\|a\|+1).
\]
For every $t\in\sigma(a)\subseteq[0,\|a\|]$ and every $n\in\N$,
\[
0\le M_a-\log(t+\varepsilon_n).
\]
For fixed $t$ the sequence $M_a-\log(t+\varepsilon_n)$ is nondecreasing and
\[
 \lim_{n\to\infty}\bigl(M_a-\log(t+\varepsilon_n)\bigr)=M_a-\log t,
\]
where $M_a-\log0=+\infty$. The monotone convergence theorem yields
\[
\int_{\sigma(a)}\bigl(M_a-\log(t+\varepsilon_n)\bigr)\,d\mu^a_{\omega}(t)
\longrightarrow
\int_{\sigma(a)}\bigl(M_a-\log t\bigr)\,d\mu^a_{\omega}(t).
\]
Since $\mu^a_{\omega}$ is a probability measure, this is equivalent to
\[
\int_{\sigma(a)}\log(t+\varepsilon_n)\,d\mu^a_{\omega}(t)
\longrightarrow
\int_{\sigma(a)}\log t\,d\mu^a_{\omega}(t)
\]
in $[-\infty,M_a]$.

Since $\varepsilon\mapsto\omega(\log(a+\varepsilon 1))$ is nondecreasing,
its limit as $\varepsilon\to0^+$ agrees with the limit along
$(\varepsilon_n)$. Hence
\[
\lim_{\varepsilon\to0^+}\omega\bigl(\log(a+\varepsilon 1)\bigr)
=
\int_{\sigma(a)}\log t\,d\mu^a_{\omega}(t).
\]
This proves \eqref{eq:state_measure_log} by Definition~\ref{def:state_det}.
\end{proof}

For invertible $a$, $\Delta_\omega(a)$ is the continuous weighted
geometric mean of the spectrum with respect to $\mu^a_\omega$
in the sense of \cite{FS}.

\begin{remark}\label{rem:zero_det}
We extend $\mu_\omega^a$ by zero outside $\sigma(a)$ and regard it
as a measure on $\RE$.
Equation~\eqref{eq:state_measure_log} gives
\[
\Delta_{\omega}(a)=0
\quad\Longleftrightarrow\quad
\int_{\sigma(a)}\log t\,d\mu^a_{\omega}(t)=-\infty.
\]
In particular, $\mu^a_{\omega}(\{0\})>0$ implies $\Delta_\omega(a)=0$.
\end{remark}

Fix $a\in\A_+$ and let $\mu$ be a Borel probability
measure on $\sigma(a)$. The number
\[
\exp\!\left(\int_{\sigma(a)} \log t\,d\mu(t)\right)
\]
is the determinant of $a$ with respect to a state on $C^*(a,1)$.
Indeed, the state
\[
\omega_\mu(f(a)):=\int_{\sigma(a)}f(t)\,d\mu(t),\qquad f\in C(\sigma(a)),
\]
satisfies
\[
\Delta_{\omega_\mu}(a)=\exp\!\left(\int_{\sigma(a)} \log t\,d\mu(t)\right).
\]
For a unit vector $x\in H$ we write
\[
\omega_x(T):=\langle Tx,x\rangle,\qquad T\in \mathcal B(H),
\]
and denote by $P_x$ the orthogonal projection onto $\C x$. Then
\[
\Tr(P_xT)=\langle Tx,x\rangle
\qquad (T\in\mathcal B(H)).
\]
For $A\in\mathcal B(H)_+$ we write
\[
\mu_x^A:=\mu_{\omega_x}^A,
\qquad
\Delta_x(A):=\Delta_{\omega_x}(A).
\]
Let $\rho$ be a density operator on $H$, that is, a positive operator
of trace class with $\Tr\rho=1$. Then
\[
\omega_\rho(T):=\Tr(\rho T),\qquad T\in \mathcal B(H),
\]
defines a normal state on $\mathcal B(H)$. Conversely, every normal
state on $\mathcal B(H)$ arises in this way from a unique density
operator. We write
\[
\mu_\rho^A:=\mu_{\omega_\rho}^A,
\qquad
\Delta_\rho(A):=\Delta_{\omega_\rho}(A).
\]
Let $E_A$ be the projection-valued spectral measure of $A$.
For every Borel set $F\subseteq\RE$, the spectral theorem gives
$\mu_x^A(F)=\langle E_A(F)x,x\rangle$ and
$\mu_\rho^A(F)=\Tr(\rho E_A(F))$.

For a fixed density matrix $\rho\in M_n(\C)$, the map $A\mapsto\Delta_\rho(A)$
on positive definite matrices is unitarily invariant precisely when
$\rho=I/n$ (Proposition~\ref{prop:fixed_state_not_spectral}).

\begin{remark}
Let $P$ be an orthogonal projection of rank $n\ge1$ on $H$ and put
$\rho=P/n$. Cyclicity of the trace and $P^2=P$ give
$$
    \omega_\rho(B)=\frac1n\Tr(PB)=\frac1n\Tr(PBP),
  \qquad B\in\mathcal B(H).
$$
In particular, for $A\in\mathcal B(H)_+$,
\begin{equation}\label{e:finite-rank-trace}
    n\log\Delta_\rho(A)
    ={\lim_{\varepsilon\to 0^+}}\Tr\left(P\log(A+\varepsilon I)P\right).
\end{equation}
For each $\varepsilon>0$, $\log(A+\varepsilon I)$ is bounded
and the trace in \eqref{e:finite-rank-trace} is finite. Its limit may
be $-\infty$ even when $A$ is one-to-one.
\end{remark}

The scalar spectral measure associated with a normal state is a
weighted sum of the scalar spectral measures associated with vector states.

\begin{proposition}\label{prop:normal_average}
Let $A$ be a bounded positive operator on a complex Hilbert space $H$
and let $\rho$ be a density operator on $H$. Write the spectral
decomposition of $\rho$ corresponding to its nonzero eigenvalues as
\[
\rho=\sum_{j=1}^{N_\rho} s_j P_{x_j},
\]
where $N_\rho\in\N\cup\{\infty\}$, $(x_j)_{j=1}^{N_\rho}$ is an
orthonormal family, $s_j>0$ and $\sum_{j=1}^{N_\rho}s_j=1$.
The series converges in trace norm. We have
\begin{equation}\label{eq:measure_mixture}
\mu^A_\rho=\sum_{j=1}^{N_\rho}s_j\,\mu^A_{x_j}
\end{equation}
as probability measures on $\sigma(A)$. Consequently,
\begin{equation}\label{eq:normal_average_formula}
\log\Delta_\rho(A)=\sum_{j=1}^{N_\rho}s_j\log\Delta_{x_j}(A)\in[-\infty,\infty),
\end{equation}
with the convention for weighted sums given above. Hence
\[
\Delta_\rho(A)=\exp\!\left(\sum_{j=1}^{N_\rho}s_j\log\Delta_{x_j}(A)\right).
\]
\end{proposition}

\begin{proof}
Since the spectral decomposition of $\rho$ converges in trace norm,
for every Borel set $F\subseteq\sigma(A)$ we have
\[
 \mu_\rho^A(F)=\Tr(\rho E_A(F))
 =\sum_{j=1}^{N_\rho}s_j\langle E_A(F)x_j,x_j\rangle
 =\sum_{j=1}^{N_\rho}s_j\mu_{x_j}^A(F).
\]
This proves \eqref{eq:measure_mixture}. The tail after $m$ terms is
a positive measure of total mass $\sum_{m<j\le N_\rho}s_j$, so the
series converges in total variation.

Put $M_A=\log(\|A\|+1)$. Applying Tonelli's theorem to the
nonnegative function $M_A-\log t$ and using
Proposition~\ref{prop:spectral_measure}, we obtain
\begin{align*}
 M_A-\log\Delta_\rho(A)
 &=\int_{\sigma(A)}(M_A-\log t)\,d\mu_\rho^A(t)\\
 &=\sum_{j=1}^{N_\rho}s_j
   \int_{\sigma(A)}(M_A-\log t)\,d\mu_{x_j}^A(t)\\
 &=\sum_{j=1}^{N_\rho}s_j\bigl(M_A-\log\Delta_{x_j}(A)\bigr).
\end{align*}
By our convention for weighted sums, this gives
\eqref{eq:normal_average_formula}. Exponentiation gives the last identity.
\end{proof}

Thus $\Delta_\rho(A)$ is a weighted geometric mean of the determinants
$\Delta_{x_j}(A)$. If $\rho$ has finite rank, the sum in
\eqref{eq:normal_average_formula} is $-\infty$ if and only if
$\Delta_{x_j}(A)=0$ for some $j$ with $s_j>0$.

For equal weights, Jensen's inequality gives an upper bound for the
state determinant in terms of the determinant of the compression.

\begin{corollary}\label{cor:compression}
Let $A\in\mathcal B(H)_+$ and let $P$ be an orthogonal projection
of rank $n\ge1$. Denote the compression of $A$ to $PH$ by
$A_P=PAP|_{PH}$. Then
$$
  \Delta_{P/n}(A)^n\le\det A_P.
$$
If $A_P$ is positive definite, equality holds if and only if $P$ commutes with $A$.
If $A_P$ is singular, both sides vanish.
\end{corollary}

\begin{proof}
Choose an orthonormal basis $x_1,\ldots,x_n$ of $PH$ consisting of
eigenvectors of $A_P$, with corresponding eigenvalues
$\lambda_1,\ldots,\lambda_n$. Applying Proposition~\ref{prop:normal_average}
to $P/n$ and Jensen's inequality to the scalar spectral measures
$\mu_{x_j}^A$ of Proposition~\ref{prop:spectral_measure}, we obtain
$$
  \Delta_{P/n}(A)^n=\prod_{j=1}^n\Delta_{x_j}(A)
  \le\prod_{j=1}^n\langle Ax_j,x_j\rangle
  =\prod_{j=1}^n\lambda_j=\det A_P.
$$
Suppose $A_P$ is positive definite. Equality in the product holds
if and only if $\Delta_{x_j}(A)=\langle Ax_j,x_j\rangle$ for
every $j$. By strict concavity of the logarithm, this holds precisely
when each $\mu_{x_j}^A$ is the point mass at $\lambda_j$, that is,
when $Ax_j=\lambda_jx_j$ for every $j$. This is equivalent to $PH$
being a reducing subspace for $A$.
If $A_P$ is singular, the inequality gives $\Delta_{P/n}(A)^n=0=\det A_P$.
\end{proof}

\section{Properties of state determinants and their lower envelopes}\label{sec:properties}

We extend the properties of $\Delta_\omega$ proved in \cite{FS,HS22}
for positive invertible elements to the full positive cone.
We use the convention for logarithmic integrals in Section~\ref{sec:states}.

\begin{proposition}\label{prop:basic_state_props}
Let $\A$ be a $C^*$-algebra with unity, $a,b\in\A_+$ and
$\omega\in S(\A)$.
\begin{enumerate}\itemsep2mm
\item $\Delta_\omega(1)=1$ and
\[
\Delta_{\omega}(ta)=t\,\Delta_{\omega}(a)
\qquad (t\ge 0).
\]

\item If $a\le b$, then $\Delta_{\omega}(a)\le \Delta_{\omega}(b)$.

\item Jensen's inequality gives
\[
\Delta_{\omega}(a)\le \omega(a).
\]
If $a$ is invertible, then
\[
\omega(a^{-1})^{-1}\le \Delta_{\omega}(a).
\]

\item If $a$ is invertible and $p\in \RE$, then
\[
\Delta_{\omega}(a^p)=\Delta_{\omega}(a)^p.
\]
For $p>0$ the identity also holds when $a$ is not invertible.

\item If $a$ and $b$ commute, then $ab\in\A_+$ and
\[
\Delta_{\omega}(ab)=\Delta_{\omega}(a)\Delta_{\omega}(b).
\]

\item For $0<\theta<1$ we have
\[
\Delta_{\omega}((1-\theta)a+\theta b)
\ge \Delta_{\omega}(a)^{1-\theta}\Delta_{\omega}(b)^\theta.
\]
\end{enumerate}
\end{proposition}

\begin{proof}
Put $\mu=\mu_\omega^a$. For every nonnegative continuous function $h$
on $\sigma(a)$, the measure $\mu_\omega^{h(a)}$ is the image of $\mu$
under $h$, by \eqref{eq:state_measure_rep}. Thus
\[
 \log\Delta_\omega(h(a))
 =\int_{\sigma(a)}\log h(\lambda)\,d\mu(\lambda).
\]
In particular, $\Delta_\omega(1)=1$ and $\Delta_\omega(0)=0$.
Taking $h(\lambda)=t\lambda$ for $t>0$ and $h(\lambda)=\lambda^p$
for $p>0$ gives
\[
 \log\Delta_\omega(ta)=\log t+\log\Delta_\omega(a),\qquad
 \log\Delta_\omega(a^p)=p\log\Delta_\omega(a).
\]
Both identities hold also when the logarithmic integral is $-\infty$.
If $a$ is invertible, the second holds for every $p\in\RE$.
This proves \textup{(1)} and \textup{(4)}.

For $\varepsilon>0$ put $a_\varepsilon=a+\varepsilon 1$ and
$b_\varepsilon=b+\varepsilon 1$. Operator monotonicity of the
logarithm gives $\log a_\varepsilon\le\log b_\varepsilon$ if $a\le b$.
Operator concavity gives
\[
 \log\bigl((1-\theta)a_\varepsilon+\theta b_\varepsilon\bigr)
 \ge (1-\theta)\log a_\varepsilon+\theta\log b_\varepsilon.
\]
Applying $\omega$, exponentiating and letting $\varepsilon\to0^+$
proves \textup{(2)} and \textup{(6)}.

By Jensen's inequality,
\[
 \log\Delta_\omega(a_\varepsilon)
 =\int_{\sigma(a)}\log(\lambda+\varepsilon)\,d\mu(\lambda)
 \le\log\bigl(\omega(a)+\varepsilon\bigr).
\]
Hence $\Delta_\omega(a)\le\omega(a)$. For invertible $a$, applying
this bound to $a^{-1}$ and using \textup{(4)} gives
$\Delta_\omega(a)^{-1}\le\omega(a^{-1})$. This proves \textup{(3)}.

Finally, suppose that $a$ and $b$ commute. Then $ab=a^{1/2}ba^{1/2}\ge0$
and $\log(a_\varepsilon b_\varepsilon)=\log a_\varepsilon+\log b_\varepsilon$
by functional calculus. For $0<\varepsilon\le1$ and
$C=\|a\|+\|b\|+1$ we have
\[
 ab\le a_\varepsilon b_\varepsilon\le ab+C\varepsilon 1.
\]
By \textup{(2)},
\[
 \Delta_\omega(ab)\le
 \Delta_\omega(a_\varepsilon)\Delta_\omega(b_\varepsilon)
 \le\Delta_\omega(ab+C\varepsilon 1).
\]
Letting $\varepsilon\to0^+$ proves \textup{(5)}.
\end{proof}

\begin{remark}
For positive invertible operators with spectra in a fixed interval $[m,M]$,
where $0<m<M$, refinements involving Specht ratios and generalized
Kantorovich constants, Oppenheim-type inequalities, and bounds in terms
of the Kantorovich ratio are given in \cite[Section~2]{HS22}, \cite{FIS},
\cite{HS21}, and \cite{Dra24}.
Hiramatsu and Seo \cite[pp.~6--7]{HS22} showed that, for a
general state, the determinant of the operator geometric mean of two
positive invertible operators need not equal the geometric mean of
their determinants.
\end{remark}

For vector states and positive invertible operators, the Minkowski
inequality follows from \cite[Theorem~6]{FS} by dividing each summand
by its determinant and using homogeneity.

For positive invertible operators $C,D$ and a unit vector $x$, the
Minkowski inequality also follows from Dragomir's inequality
\cite[Corollary~2.2, (2.13)]{Dragomir} with $\gamma=\Delta_x(C)$ and
$\delta=\Delta_x(D)$. The GNS representation extends this argument
to arbitrary states and positive invertible elements.

For a state $\omega$ on $M_d(\C)$, the map $\Phi(X)=\omega(X)I_d$
is positive and satisfies $\Phi(I_d)=I_d$. For positive definite $X$,
\[
 \Tr\exp\bigl(\Phi(\log X)\bigr)=d\,\Delta_\omega(X).
\]
Applying \cite[Theorem~4.10]{KianSeoMinkowski} to $\Phi$ therefore
gives the Minkowski inequality with constant one.
The operator inequalities in \cite[Corollary~4.8]{KianSeoMinkowski}
involve constants depending on $M/m$ for $mI\le A,B\le MI$, $0<m<M$.
Concavity in the matrix case also follows from
\cite[Corollary~3.7(1)]{Hiai2013} by taking
$\Phi=\Psi=\omega/2$, the scalar anti-norm $s\mapsto s$ and the
pair $(A,A)$.

\begin{theorem}\label{thm:minkowski_state}
Let $\A$ be a $C^*$-algebra with unity, let $a,b\in\A_+$, and let
$\omega\in S(\A)$. Then
\begin{equation}\label{eq:minkowski_state}
 \Delta_\omega(a+b)\geq\Delta_\omega(a)+\Delta_\omega(b).
\end{equation}
Consequently, $\Delta_\omega$ is concave on $\A_+$.
\end{theorem}

\begin{proof}
Put $\alpha=\Delta_\omega(a)$ and $\beta=\Delta_\omega(b)$.
If $\alpha=0$ or $\beta=0$, then \eqref{eq:minkowski_state} follows
from monotonicity. Otherwise, put $t=\alpha/(\alpha+\beta)$. By
Proposition~\ref{prop:basic_state_props}\textup{(1), (6)},
\begin{align*}
 \Delta_\omega\!\left(\frac{a+b}{\alpha+\beta}\right)
 &=\Delta_\omega\!\left(t\frac a\alpha+(1-t)\frac b\beta\right)\\
 &\ge\Delta_\omega(a/\alpha)^t\Delta_\omega(b/\beta)^{1-t}=1.
\end{align*}
Homogeneity gives \eqref{eq:minkowski_state}. For $0\le t\le1$,
homogeneity and superadditivity give
\[
 \Delta_\omega((1-t)a+tb)
 \ge(1-t)\Delta_\omega(a)+t\Delta_\omega(b),
\]
which proves concavity.
\end{proof}

For a faithful tracial state on a finite von Neumann algebra, Ga\'al
and Nayak \cite[Theorem~3.1]{GaalNayak} characterized equality in the Minkowski
inequality when one summand is invertible. For a general state,
the equality criterion involves the cyclic subspace generated by
the GNS vector $\xi$ under $\pi(a+b)$.

\begin{proposition}\label{prop:state_minkowski_equality}
Let $\omega\in S(\A)$, let $a,b\in\A_+$ and let $(\pi,H,\xi)$ be the
GNS representation of $\omega$. Put
\[
 A=\pi(a),\quad B=\pi(b),\quad S=A+B,\quad
 K=\overline{\operatorname{span}}\{S^j\xi:j=0,1,\ldots\}.
\]
If $\Delta_\omega(a+b)=0$, then equality holds in
\eqref{eq:minkowski_state}. If $\Delta_\omega(a+b)>0$, then equality
holds if and only if there is a $c\in[0,1]$ such that
\[
 Au=cSu\qquad(u\in K).
\]
In this case $c=\Delta_\omega(a)/\Delta_\omega(a+b)$.
\end{proposition}

\begin{proof}
Put $\alpha=\Delta_\omega(a)$, $\beta=\Delta_\omega(b)$ and
$\gamma=\Delta_\omega(a+b)$. For $\varepsilon>0$, continuous
functional calculus gives
$\pi(\log(a+\varepsilon 1))=\log(A+\varepsilon I)$, and similarly
for $b$ and $a+b$. Thus $\alpha=\Delta_\xi(A)$,
$\beta=\Delta_\xi(B)$ and $\gamma=\Delta_\xi(S)$.
If $\gamma=0$, monotonicity gives $\alpha=\beta=0$.

Suppose that $\gamma=\alpha+\beta>0$. We first show that
\[
 K=\overline{\operatorname{span}}\{(S+rI)^{-1}\xi:r>0\}.
\]
Indeed, $K$ reduces $S$, so every vector on the right belongs to $K$.
If $u$ is orthogonal to every $(S+rI)^{-1}\xi$ with $r>0$, the expansion
\[
 (S+rI)^{-1}\xi=\sum_{j=0}^\infty(-1)^j r^{-j-1}S^j\xi
 \qquad(r>\|S\|)
\]
and uniqueness of the coefficients of a power series give
$\langle S^j\xi,u\rangle=0$ for every $j\ge0$.

Assume first that $\alpha,\beta>0$. Set $t=\alpha/\gamma$,
$X=A/\alpha$, $Y=B/\beta$ and $W=S/\gamma=tX+(1-t)Y$.
By homogeneity $\Delta_\xi(X)=\Delta_\xi(Y)=\Delta_\xi(W)=1$.
For $r>0$ put $C=X+rI$, $D=Y+rI$ and $h=(W+rI)^{-1}\xi$.
Expanding the squares and using $(tC+(1-t)D)h=\xi$ gives
\begin{align*}
 &t\langle C^{-1}\xi,\xi\rangle
 +(1-t)\langle D^{-1}\xi,\xi\rangle-\langle h,\xi\rangle\\
 &\qquad=t\|C^{-1/2}(\xi-Ch)\|^2
       +(1-t)\|D^{-1/2}(\xi-Dh)\|^2.
\end{align*}
By the integral representation of the logarithm, the integral of the
left-hand side over $[\varepsilon,\infty)$ is
\[
 \langle(\log(W+\varepsilon I)-t\log(X+\varepsilon I)
                  -(1-t)\log(Y+\varepsilon I))\xi,\xi\rangle.
\]
It tends to zero as $\varepsilon\to0^+$ since all three determinants
are one. Both squared norms are nonnegative and continuous in $r$,
and their coefficients are positive. Thus $Ch=Dh=\xi$ for every $r>0$.
It follows that $Xh=Wh$, or equivalently $Ah=tSh$. As $r$ ranges
over $(0,\infty)$, the vectors $h=\gamma(S+\gamma rI)^{-1}\xi$
span a dense subspace of $K$. Hence $Au=tSu$ for all $u\in K$.

If $\alpha=\gamma>0$ and $\beta=0$, then
\begin{align*}
 &\int_\varepsilon^\infty
 \langle((A+rI)^{-1}-(S+rI)^{-1})\xi,\xi\rangle\,dr\\
 &\qquad=\langle(\log(S+\varepsilon I)-\log(A+\varepsilon I))\xi,\xi\rangle
\end{align*}
tends to zero as $\varepsilon\to0^+$. Since $A\le S$, the difference
of the resolvents is positive. The integrand is therefore nonnegative
and continuous on $(0,\infty)$, so it vanishes identically. Hence
$(A+rI)^{-1}\xi=(S+rI)^{-1}\xi$ for every $r>0$. Multiplying by
$A+rI$ gives $B(S+rI)^{-1}\xi=0$. Thus $B$ vanishes on $K$, so $c=1$.
Interchanging $A$ and $B$ gives $c=0$ when $\alpha=0$ and $\beta=\gamma>0$.

Conversely, suppose that $Au=cSu$ for all $u\in K$. Then
$Bu=(1-c)Su$ on $K$. Since $K$ reduces $S$, it is invariant under
both $A$ and $B$, and hence reduces both by self-adjointness.
As $\xi\in K$, we can compute the three determinants on $K$.
Homogeneity gives $\alpha=c\gamma$ and $\beta=(1-c)\gamma$.
\end{proof}

The condition on $K$ cannot be replaced by equality of the compressions
of $A$ and $cS$ to $K$. For example, take $A$ and $B$ to be the two
coordinate projections on $\C^2$ and $\xi=(1,1)/\sqrt2$. Then $S=I$,
$K=\C\xi$, and for $c=1/2$ the compressions of $A$ and $cS$ to
$K$ both equal $\tfrac12 I_K$. However,
$\Delta_\xi(A)=\Delta_\xi(B)=0$ and $\Delta_\xi(S)=1$.

\begin{corollary}\label{cor:faithful_minkowski_equality}
Let $\omega$ be a faithful state on $\A$, and let $a,b\in\A_+$.
Equality holds in \eqref{eq:minkowski_state} if and only if
$\Delta_\omega(a+b)=0$ or $a$ and $b$ are linearly dependent.
In particular, for invertible $a,b$ equality holds if and only if
$a$ and $b$ are positive scalar multiples of one another.
\end{corollary}

\begin{proof}
Assume equality and $\Delta_\omega(a+b)>0$. With the notation of
Proposition~\ref{prop:state_minkowski_equality}, we have $\xi\in K$ and hence
\[
 \omega\bigl((a-c(a+b))^2\bigr)=\|(A-cS)\xi\|^2=0.
\]
Faithfulness implies $a=c(a+b)$. Conversely, if $a,b$ are linearly
dependent and both are nonzero, positivity makes them positive scalar
multiples of one another. Homogeneity gives equality, also when one
summand is zero. If $\Delta_\omega(a+b)=0$, use monotonicity.
\end{proof}

For the normalized trace on $M_3(\C)$, two mutually orthogonal
rank-one projections give equality in \eqref{eq:minkowski_state}
although they are linearly independent. Indeed, their sum has rank
two and hence determinant zero.

Faithfulness is essential in Corollary~\ref{cor:faithful_minkowski_equality}.
For the state $\omega(x,y)=x$ on $\C\oplus\C$, we have
$\Delta_\omega(a)=a_1$ for every $a=(a_1,a_2)\ge0$. Thus equality
holds in \eqref{eq:minkowski_state} even for linearly independent
positive invertible elements.

\begin{corollary}\label{cor:shift_state}
Let $a,b\in\A_+$ and let $\omega\in S(\A)$. Then
\begin{equation}\label{eq:shift_state}
 \Delta_\omega(a+b)
 \geq\Delta_\omega(a)+\Delta_\omega(b)
 \geq\Delta_\omega(a)+\inf\sigma(b).
\end{equation}
In particular,
\begin{equation}\label{eq:shift_scalar}
 \Delta_\omega(a+t1)\geq\Delta_\omega(a)+t
 \qquad(t\geq0).
\end{equation}
The coefficient of $t$ in \eqref{eq:shift_scalar} is best possible.
\end{corollary}

\begin{proof}
The first inequality is Theorem~\ref{thm:minkowski_state}. By monotonicity,
$b\geq(\inf\sigma(b))1$ implies
$\Delta_\omega(b)\geq\inf\sigma(b)$. The scalar case follows from
$\Delta_\omega(t1)=t$. Equality holds for scalar $a$ and $b$.
\end{proof}

\begin{definition}\label{def:lower_state_envelope}
Let $\A$ be a $C^*$-algebra with unity and let $\mathfrak S$ be
a nonempty subset of $S(\A)$. For $a\in\A_+$ we define the
\emph{lower envelope} of the determinants associated with the states
in $\mathfrak S$ by
\[
\underline\Delta_{\mathfrak S}(a):=\inf_{\omega\in \mathfrak S}\Delta_{\omega}(a).
\]
\end{definition}

\begin{proposition}\label{prop:envelope_props}
Let $\A$ be a $C^*$-algebra with unity, let
$\mathfrak S\subseteq S(\A)$ be nonempty, and let $a,b\in\A_+$.
\begin{enumerate}\itemsep2mm
\item $\underline\Delta_{\mathfrak S}(ta)
=t\,\underline\Delta_{\mathfrak S}(a)$ for all $t\geq0$.
\item If $a\leq b$, then
$\underline\Delta_{\mathfrak S}(a)
\leq\underline\Delta_{\mathfrak S}(b)$.
\item 
$
 \underline\Delta_{\mathfrak S}(a+b)
 \geq
 \underline\Delta_{\mathfrak S}(a)+
 \underline\Delta_{\mathfrak S}(b).
$
Consequently, $\underline\Delta_{\mathfrak S}$ is concave.
\item $\underline\Delta_{\mathfrak S}(b)\geq\inf\sigma(b)$.
\end{enumerate}
Combining \textup{(3)} and \textup{(4)} gives
\[
 \underline\Delta_{\mathfrak S}(a+b)\geq
 \underline\Delta_{\mathfrak S}(a)+\inf\sigma(b).
\]
\end{proposition}

\begin{proof}
The first two assertions follow from homogeneity and monotonicity of
$\Delta_\omega$ by taking infima. For superadditivity,
Theorem~\ref{thm:minkowski_state} gives
\[
 \Delta_\omega(a+b)\geq\Delta_\omega(a)+\Delta_\omega(b)
 \qquad(\omega\in\mathfrak S).
\]
Taking infima and using
$\inf_\omega(f_\omega+g_\omega)
\geq\inf_\omega f_\omega+\inf_\omega g_\omega$ proves (3).
Concavity follows from (1) and (3).
For (4), apply (2) to $b\geq(\inf\sigma(b))1$ and use
$\underline\Delta_{\mathfrak S}(1)=1$ and (1).
\end{proof}

\begin{proposition}\label{prop:envelope_regularity}
Let $\A$ be a $C^*$-algebra with unity and let
$\varnothing\ne\mathfrak S\subseteq S(\A)$.
The lower envelope $F=\underline\Delta_{\mathfrak S}$ is upper
semicontinuous in norm on $\A_+$. For $0<c\leq M$ and
$c1\leq a,b\leq M1$,
\[
|F(a)-F(b)|\leq\frac{M}{c}\|a-b\|.
\]
In particular, $F$ is locally Lipschitz on the set of positive
invertible elements.
\end{proposition}
\begin{proof}
For each $\omega\in\mathfrak S$ and $\varepsilon>0$, the function
$a\mapsto\exp\bigl(\omega(\log(a+\varepsilon1))\bigr)$ is continuous
in norm. By Definition~\ref{def:state_det} and the operator
monotonicity of the logarithm,
\[
F(a)=\inf_{\substack{\omega\in\mathfrak S\\\varepsilon>0}}
\exp\bigl(\omega(\log(a+\varepsilon1))\bigr),
\]
so $F$ is upper semicontinuous. For $c1\leq a,b\leq M1$, the resolvent
identity and the integral representation of the logarithm give
\[
\|\log a-\log b\|\leq\|a-b\|\int_0^\infty(c+t)^{-2}\,dt
=\frac{\|a-b\|}{c}.
\]
Both $\omega(\log a)$ and $\omega(\log b)$ are at most $\log M$.
The mean value theorem for the exponential function therefore gives
\[
|\Delta_\omega(a)-\Delta_\omega(b)|\leq (M/c)\|a-b\|
\]
for every state $\omega$. Taking the infimum over $\omega\in\mathfrak S$
in $\Delta_\omega(a)\leq\Delta_\omega(b)+(M/c)\|a-b\|$ gives
$F(a)\leq F(b)+(M/c)\|a-b\|$. Interchanging $a$ and $b$ proves
the estimate for $F$.
\end{proof}

\section{Infima over states on a $C^*$-algebra and its quotients}\label{sec:collapse}

For a fixed positive element $a$, the determinant $\Delta_\omega(a)$
depends only on the restriction of $\omega$ to $C^*(a,1)$. We use this
observation to compute the infimum over all states, first in $\A$ and
then in a quotient of $\A$.

\begin{lemma}\label{lem:restriction_to_generated_algebra}
Let $\A$ be a $C^*$-algebra with unity, let $a\in\A_+$, and put
\[
\mathcal C_a:=C^*(a,1).
\]
Then the restriction map
\[
R:S(\A)\to S(\mathcal C_a),
\qquad
R(\omega):=\omega|_{\mathcal C_a},
\]
is onto. Moreover, if $\omega\in S(\A)$ and $\varphi:=\omega|_{\mathcal C_a}$, then
\begin{equation}\label{eq:restriction_det_agreement}
\Delta_\omega(a)=\Delta_\varphi(a),
\end{equation}
where the determinant on the right is computed in the
$C^*$-subalgebra $\mathcal C_a$ with the same unity as $\A$.
\end{lemma}

\begin{proof}
For $\varphi\in S(\mathcal C_a)$ we have
\[
\|\varphi\|=\varphi(1)=1.
\]
By the Hahn--Banach theorem there exists $\widetilde\varphi\in\A^*$ such that
\[
\widetilde\varphi|_{\mathcal C_a}=\varphi,
\qquad
\|\widetilde\varphi\|=\|\varphi\|=1.
\]
Since $1\in\mathcal C_a$,
\[
\widetilde\varphi(1)=\varphi(1)=1=\|\widetilde\varphi\|.
\]
For a $C^*$-algebra with unity, a bounded linear functional $\psi$ is positive if and only if
\[
\|\psi\|=\psi(1)
\qquad\text{and}\qquad
\psi(1)\ge0.
\]
Thus $\widetilde\varphi$ is positive. Since $\widetilde\varphi(1)=1$,
it is a state extending $\varphi$, so $R$ is onto.

For every $\varepsilon>0$, the element $a+\varepsilon 1$ is positive and invertible in $\mathcal C_a$, and continuous functional calculus in $\mathcal C_a$ gives
\[
\log(a+\varepsilon 1)\in\mathcal C_a.
\]
Therefore
\[
\omega(\log(a+\varepsilon 1))
=
\varphi(\log(a+\varepsilon 1))
\qquad(\varepsilon>0).
\]
Taking exponentials and then passing to the limit $\varepsilon\to0^+$ proves \eqref{eq:restriction_det_agreement}.
\end{proof}

\begin{lemma}\label{lem:det_functoriality}
Let $\A$ and $\mathcal B$ be $C^*$-algebras with unity and let
$\pi:\A\to\mathcal B$ be a $*$-homomorphism satisfying
$\pi(1_{\mathcal A})=1_{\mathcal B}$. If $a\in\A_+$ and
$\eta\in S(\mathcal B)$, then
\[
\Delta_{\eta\circ\pi}(a)=\Delta_\eta(\pi(a)).
\]
\end{lemma}

\begin{proof}
By continuous functional calculus, for every $\varepsilon>0$ we have
\[
\pi(\log(a+\varepsilon 1_{\mathcal A}))
=
\log(\pi(a)+\varepsilon 1_{\mathcal B}).
\]
Therefore
\[
(\eta\circ\pi)(\log(a+\varepsilon 1_{\mathcal A}))
=
\eta(\log(\pi(a)+\varepsilon 1_{\mathcal B})).
\]
Exponentiating and passing to the limit $\varepsilon\to0^+$ gives the assertion.
\end{proof}

The vector-state formula in the next proposition was proved in
\cite[Proposition~2.2]{AhagCzyzPeralaVirtanen2026}.

\begin{proposition}\label{prop:full_state_env}
Let $\A$ be a $C^*$-algebra with unity and let $a\in \A$ be positive. Then
\begin{equation}\label{eq:all_states_infimum}
\underline\Delta_{S(\mathcal A)}(a)=\inf\sigma(a).
\end{equation}
If $\A=\mathcal B(H)$ for a nonzero Hilbert space $H$ and $A\in\mathcal B(H)_+$, then
\begin{equation}\label{eq:full_normal_vector_infimum}
\inf_{\omega\in S(\mathcal B(H))}\Delta_\omega(A)
=
\inf_{\omega\in S_{\mathrm n}(\mathcal B(H))}\Delta_\omega(A)
=
\inf_{\|x\|=1}\Delta_x(A)
=
\inf\sigma(A),
\end{equation}
where $S_{\mathrm n}(\mathcal B(H))$ denotes the normal state space and $\Delta_x=\Delta_{\omega_x}$ for the vector state $\omega_x(T)=\langle Tx,x\rangle$.
\end{proposition}

\begin{proof}
Put $m=\min\sigma(a)$ and $\mathcal C_a=C^*(a,1)$. By
Lemma~\ref{lem:restriction_to_generated_algebra},
\begin{equation}\label{eq:state_values_restrict_to_Ca}
 \{\Delta_\omega(a):\omega\in S(\A)\}
 =\{\Delta_\varphi(a):\varphi\in S(\mathcal C_a)\}.
\end{equation}
For every state $\omega$ on $\A$, Proposition~\ref{prop:basic_state_props}
gives
\[
 m=\Delta_\omega(m1)\le\Delta_\omega(a)\le\omega(a).
\]
Under the identification $\mathcal C_a=C(\sigma(a))$, evaluation at
$m$ extends to a state $\omega_m$ on $\A$ by the same lemma.
Since $\omega_m(a)=m$, both inequalities are equalities for
$\omega_m$. This proves \eqref{eq:all_states_infimum}.

Now let $A\in\mathcal B(H)_+$ and put $m=\min\sigma(A)$. Every vector
state is normal, so
\begin{equation}\label{eq:vector_inf_lower_m}
 m=\inf_{\omega\in S(\mathcal B(H))}\Delta_\omega(A)
 \le\inf_{\omega\in S_{\mathrm n}(\mathcal B(H))}\Delta_\omega(A)
 \le\inf_{\|x\|=1}\Delta_x(A).
\end{equation}
By Proposition~\ref{prop:basic_state_props}\textup{(3)} and the spectral theorem,
\begin{equation}\label{eq:vector_inf_equals_m}
 \inf_{\|x\|=1}\Delta_x(A)
 \le\inf_{\|x\|=1}\langle Ax,x\rangle=m.
\end{equation}
Together, \eqref{eq:vector_inf_lower_m} and \eqref{eq:vector_inf_equals_m}
prove \eqref{eq:full_normal_vector_infimum}.
\end{proof}

More generally, every Borel probability measure on $\sigma(a)$ occurs
as $\mu_\omega^a$. Indeed, integration against the measure defines a
state on $C(\sigma(a))$, which extends to $\A$ by
Lemma~\ref{lem:restriction_to_generated_algebra}.

The construction of a unit vector $x$ with $\Delta_x(A)=0$ when
$\inf\sigma(A)=0$ is given in
\cite[remark following Proposition~2.3]{AhagCzyzPeralaVirtanen2026}.
We recall it for use in Proposition~\ref{prop:s_zero_locus}.

\begin{proposition}\label{prop 4.4}
Let $H$ be a nonzero complex Hilbert space, let $A\in\mathcal B(H)_+$, and
put $c=\inf\sigma(A)$. If $c>0$, the infimum of $\Delta_\omega(A)$ over
all normal states $\omega$ on $\mathcal B(H)$ is attained if and only if
$c$ is an eigenvalue of $A$.
More precisely, for $c>0$ a normal state with density
operator $\rho$ attains the infimum if and only if
$\overline{\operatorname{ran}\rho}\subseteq\ker(A-cI)$.
If $c=0$, there exists a unit vector $x\in H$
such that $\Delta_x(A)=0$.
\end{proposition}

\begin{proof}
If $c>0$, put $T=\log A-(\log c)I\geq0$. For a normal state with
density operator $\rho=\sum_js_jP_{x_j}$, where the $x_j$ are
orthonormal, $s_j>0$ and $\sum_js_j=1$, the equality
$\Delta_\rho(A)=c$ is equivalent to
\[
\sum_js_j\langle Tx_j,x_j\rangle=0.
\]
Every summand is nonnegative. Hence the sum vanishes if and
only if every $x_j$ belongs to $\ker T=\ker(A-cI)$. The closed linear
span of the $x_j$ is $\overline{\operatorname{ran}\rho}$. If $c$ is
an eigenvalue, any unit vector in $\ker(A-cI)$ gives a minimizing
vector state.

Suppose $c=0$. If $\ker A\ne\{0\}$, take any unit vector in $\ker A$.
Otherwise zero belongs to $\sigma(A)$ but is not an eigenvalue.
Since $A$ is self-adjoint, zero is not isolated in $\sigma(A)$.
We can therefore choose recursively pairwise disjoint compact intervals
$I_n\subseteq(0,e^{-n^3})$ with $E_A(I_n)\ne0$.
Choose unit vectors $e_n\in E_A(I_n)H$ and put
\[
x=C\sum_{n\geq1}n^{-1}e_n,
\]
with $C>0$ chosen so that $\|x\|=1$.
For every Borel set $F$, $E_A(F)$ preserves each $E_A(I_n)H$.
Since the intervals are disjoint, $\langle E_A(F)e_i,e_j\rangle=0$
for $i\ne j$. Thus the scalar spectral measure $\mu_x^A$ is
$C^2\sum_{n\geq1}n^{-2}\mu_{e_n}^A$.
Since $\mu_{e_n}^A$ is supported on $I_n\subseteq(0,e^{-n^3})$, we have
\[
\int-\log\lambda\,d\mu_x^A(\lambda)
\geq C^2\sum_{n\geq1}n^{-2}n^3=+\infty.
\]
Consequently $\Delta_x(A)=0$. The construction uses a countable
orthogonal family and does not require $H$ to be separable.
\end{proof}

\begin{proposition}\label{prop:quotient_infimum}
Let $\A$ be a $C^*$-algebra with unity and let $\mathcal J$ be a
proper closed two-sided ideal of $\A$. Denote the quotient map by
$\pi_{\mathcal J}:\A\to\A/\mathcal J$. For $a\in\A_+$, put
\[
\underline\Delta_{\mathcal J}(a):=\inf_{\omega\in S(\mathcal A/\mathcal J)}\Delta_{\omega}(\pi_{\mathcal J}(a)).
\]
Then
\begin{equation}\label{eq:quotient_infimum}
\underline\Delta_{\mathcal J}(a)=\inf\sigma_{\mathcal A/\mathcal J}(\pi_{\mathcal J}(a)).
\end{equation}
The same infimum can be taken over the states on $\A$ that vanish
on $\mathcal J$. More precisely,
\begin{equation}\label{eq:quotient_states_as_annihilator_states}
\underline\Delta_{\mathcal J}(a)
=
\inf\{\Delta_\eta(a):\eta\in S(\A),\ \eta|_{\mathcal J}=0\}.
\end{equation}
In particular, if $H$ is infinite-dimensional, $\A=\mathcal B(H)$
and $\mathcal J=\mathcal K(H)$, then for every $A\in\mathcal B(H)_+$,
\[
\underline\Delta_{\mathcal K(H)}(A)=\inf\sigma_{\mathrm{ess}}(A),
\]
where
\[
\sigma_{\mathrm{ess}}(A):=\sigma_{\mathcal B(H)/\mathcal K(H)}(\pi_{\mathcal K(H)}(A)).
\]
\end{proposition}

\begin{proof}
The quotient $\A/\mathcal J$ has unity $\pi_{\mathcal J}(1)$,
and $\pi_{\mathcal J}(a)$ is positive. Applying
Proposition~\ref{prop:full_state_env} in the quotient gives
\[
\inf_{\omega\in S(\mathcal A/\mathcal J)}\Delta_{\omega}(\pi_{\mathcal J}(a))
=
\inf\sigma_{\mathcal A/\mathcal J}(\pi_{\mathcal J}(a)),
\]
which proves \eqref{eq:quotient_infimum}.

If $\omega\in S(\A/\mathcal J)$, then $\eta=\omega\circ\pi_{\mathcal J}$
is a state on $\A$ that vanishes on $\mathcal J$. Conversely, let
$\eta\in S(\A)$ satisfy $\eta|_{\mathcal J}=0$.
If $\pi_{\mathcal J}(x)=\pi_{\mathcal J}(y)$, then $x-y\in\mathcal J$
and hence $\eta(x)=\eta(y)$. Thus
\[
\omega(\pi_{\mathcal J}(x)):=\eta(x),
\qquad x\in\A,
\]
defines a linear functional on $\A/\mathcal J$. For every $j\in\mathcal J$,
\[
|\eta(x)|=|\eta(x+j)|\le \|x+j\|.
\]
Taking the infimum over $j\in\mathcal J$ gives
\[
|\omega(\pi_{\mathcal J}(x))|\le \|\pi_{\mathcal J}(x)\|.
\]
Thus $\|\omega\|\le1$, while
\[
\omega(\pi_{\mathcal J}(1))=\eta(1)=1.
\]
Hence $\|\omega\|=\omega(\pi_{\mathcal J}(1))=1$, so $\omega$ is a state.
Since $\pi_{\mathcal J}$ is onto, $\omega$ is uniquely determined by $\eta$.

For $\eta=\omega\circ\pi_{\mathcal J}$, Lemma~\ref{lem:det_functoriality} gives
\[
\Delta_\eta(a)=\Delta_\omega(\pi_{\mathcal J}(a)).
\]
Taking infima over these corresponding states proves
\eqref{eq:quotient_states_as_annihilator_states}.

For infinite-dimensional $H$, taking $\A=\mathcal B(H)$ and
$\mathcal J=\mathcal K(H)$ in \eqref{eq:quotient_infimum} gives the
assertion about the essential spectrum.
\end{proof}

If $H$ is nonzero and finite-dimensional, the only proper ideal of
$\mathcal B(H)$ is $\{0\}$, so the quotient envelope is the infimum over
all states on $\mathcal B(H)$. If $H$ is infinite-dimensional, the
Calkin quotient gives $\inf\sigma_{\mathrm{ess}}(A)$. In particular,
if $A\ge0$ is compact, then
\[
\underline\Delta_{\mathcal K(H)}(A)=0,
\]
because $\pi_{\mathcal K(H)}(A)=0$. Thus the quotient envelope vanishes
even for a one-to-one compact positive operator.

\section[Finite-rank states and weighted spectral means]{Finite-rank states and weighted spectral means}\label{sec:orbits}

For a positive semidefinite matrix $A$ and a density matrix $\rho$, we
compute the minimum and maximum of $\Delta_{U\rho U^*}(A)$ over all
unitaries $U$. Both extrema depend only on the eigenvalues of $A$ and
those of $\rho$, counted with multiplicity. The minimum gives the lower
envelope over finite-rank states with prescribed weights.
For a bounded positive operator on a Hilbert space, we express
this infimum in terms of spectral projections and determine when it
is attained. For equal weights, we compare it with the infimum of the
normalized determinants of the compressions in Theorem~\ref{main:A}.

\begin{definition}\label{def:finite_rank_state_classes}
Fix $m\in \N$ and let
\[
\Sigma_m:=\Bigl\{s=(s_1,\dots,s_m)\in [0,\infty)^m:\ s_1\ge \cdots \ge s_m,\ \sum_{j=1}^m s_j=1\Bigr\}.
\]
Let $H$ be a complex Hilbert space with $\dim H\ge m$. For $s\in \Sigma_m$ let $\mathfrak S_s(H)$ be the family of normal states
\[
\omega_{s,\mathbf x}(T):=\sum_{j=1}^m s_j\langle Tx_j,x_j\rangle,
\qquad T\in \mathcal B(H),
\]
where $\mathbf x=(x_1,\dots,x_m)$ ranges over all orthonormal
$m$-tuples in $H$. For each such tuple, put
\[
\rho_{s,\mathbf x}:=\sum_{j=1}^m s_j P_{x_j},
\]
where $P_{x_j}$ denotes the rank-one projection onto $\C x_j$. Then $\rho_{s,\mathbf x}$ is a density operator of rank $\#\{j:s_j>0\}$ and
\[
\omega_{s,\mathbf x}(T)=\Tr(\rho_{s,\mathbf x}T).
\]
If $s_j=0$, the choice of $x_j$ does not affect the state.
We define the lower envelope by
\[
\Gamma_s(A):=\inf_{\omega\in \mathfrak S_s(H)}\Delta_{\omega}(A),
\qquad A\in \mathcal B(H)_+.
\]
When $s=(1/m,\dots,1/m)$ we write
\[
\Gamma_m(A):=\Gamma_{(1/m,\dots,1/m)}(A).
\]
\end{definition}

\begin{proposition}\label{prop:s_basic}
Let $H$ be a complex Hilbert space with $\dim H\ge m$,
$s\in \Sigma_m$ and $A,B\in\mathcal B(H)_+$.
Then $\Gamma_s$ is positively homogeneous and monotone, and
\[
\Gamma_s(A+B)
\ge \Gamma_s(A)+\Gamma_s(B)
\ge \Gamma_s(A)+\inf\sigma(B).
\]
It is also unitarily invariant. For every unitary $V$ on $H$,
\[
\Gamma_s(VAV^*)=\Gamma_s(A).
\]
\end{proposition}

\begin{proof}
Because $\dim H\ge m$, the family $\mathfrak S_s(H)$ is nonempty. Let $V$ be a unitary on $H$ and let $\mathbf x=(x_1,\dots,x_m)$ be an orthonormal $m$-tuple. For every $\varepsilon>0$, functional calculus gives
\[
\log(VAV^*+\varepsilon I)=V\log(A+\varepsilon I)V^*.
\]
Hence
\begin{align*}
\omega_{s,\mathbf x}\bigl(\log(VAV^*+\varepsilon I)\bigr)
&=
\sum_{j=1}^m s_j\langle V\log(A+\varepsilon I)V^*x_j,x_j\rangle \\
&=
\sum_{j=1}^m s_j\langle \log(A+\varepsilon I)V^*x_j,V^*x_j\rangle.
\end{align*}
Exponentiating and letting $\varepsilon\to0^+$ gives
\[
\Delta_{\omega_{s,\mathbf x}}(VAV^*)
=
\Delta_{\omega_{s,V^*\mathbf x}}(A),
\]
where $V^*\mathbf x:=(V^*x_1,\dots,V^*x_m)$. The map
$\mathbf x\mapsto V^*\mathbf x$ is a bijection on the set of
orthonormal $m$-tuples in $H$. Taking infima therefore gives
$\Gamma_s(VAV^*)=\Gamma_s(A)$.

The remaining properties follow from Proposition~\ref{prop:envelope_props}
applied to $\mathfrak S_s(H)$.
\end{proof}

In finite dimensions the density matrices of the states in
$\mathfrak S_s(\C^n)$ form a single unitary orbit.

\begin{definition}\label{def:orbit_envelopes}
Let $\rho\in M_n(\C)$ be a density matrix, that is, $\rho\ge 0$ and $\Tr\rho=1$. For $A\in M_n(\C)_+$ define
\[
\Gamma^-_{\rho}(A):=\inf_{U\in \mathcal U(n)}\Delta_{U\rho U^*}(A),
\qquad
\Gamma^+_{\rho}(A):=\sup_{U\in \mathcal U(n)}\Delta_{U\rho U^*}(A),
\]
where $\mathcal U(n)$ is the unitary group of $\C^n$ and
$\Delta_\sigma$ denotes the determinant associated with the state
$T\mapsto\Tr(\sigma T)$.
\end{definition}

\begin{lemma}\label{lem:s_equals_orbit}
Let $1\le m\le n$, let $s=(s_1,\dots,s_m)\in \Sigma_m$, and define
\[
\rho_s:=\operatorname{diag}(s_1,\dots,s_m,0,\dots,0)\in M_n(\C).
\]
For $H=\C^n$ and $A\in M_n(\C)_+$ we have
\[
\Gamma_s(A)=\Gamma^-_{\rho_s}(A).
\]
\end{lemma}

\begin{proof}
Let $e_1,\dots,e_n$ be the standard basis of $\C^n$. For every unitary $U\in \mathcal U(n)$, put
\[
x_j:=Ue_j,
\qquad j=1,\dots,m.
\]
Then $(x_1,\dots,x_m)$ is an orthonormal $m$-tuple, and for every $T\in M_n(\C)$,
\begin{align*}
\Tr(U\rho_sU^*T)
&=
\Tr\!\left(\sum_{j=1}^m s_j P_{x_j}T\right) \\
&=
\sum_{j=1}^m s_j\langle Tx_j,x_j\rangle.
\end{align*}
Thus the state $T\mapsto\Tr(U\rho_sU^*T)$ belongs
to $\mathfrak S_s(\C^n)$.

Conversely, let $\mathbf x=(x_1,\dots,x_m)$ be an orthonormal $m$-tuple in $\C^n$. Extend it to an orthonormal basis $(x_1,\dots,x_n)$ of $\C^n$, and let $U\in\mathcal U(n)$ be determined by
\[
Ue_j=x_j,
\qquad j=1,\dots,n.
\]
Then, for every $T\in M_n(\C)$,
\[
\sum_{j=1}^m s_j\langle Tx_j,x_j\rangle
=
\Tr(U\rho_sU^*T).
\]
Hence
\[
\mathfrak S_s(\C^n)
=
\bigl\{T\mapsto \Tr(U\rho_sU^*T):\,U\in\mathcal U(n)\bigr\}.
\]
Taking the infimum of $\Delta_\omega(A)$ over this family proves the lemma.
\end{proof}

\begin{proposition}\label{prop:fixed_state_not_spectral}
Let $\rho\in M_n(\C)$ be a density matrix. Then the map
\[
A\longmapsto \Delta_{\rho}(A)=\exp\bigl(\Tr(\rho\log A)\bigr)
\]
on the cone of positive definite matrices is unitarily invariant
(equivalently, depends only on the eigenvalues of $A$ counted with
multiplicity) if and only if
\[
\rho=\frac1n I.
\]
In that case
\[
\Delta_{\rho}(A)=(\det A)^{1/n}.
\]
\end{proposition}

\begin{proof}
If $\rho=\frac1n I$, then
\[
\Delta_{\rho}(A)=\exp\!\left(\frac1n\Tr(\log A)\right)=(\det A)^{1/n},
\]
so the map is unitarily invariant.

Conversely, assume that
\[
\Delta_{\rho}(UAU^*)=\Delta_{\rho}(A)
\]
for every unitary $U$ and every positive definite $A$. Taking logarithms gives
\[
\Tr(\rho\log(UAU^*))=\Tr(\rho\log A).
\]
By functional calculus,
\[
\log(UAU^*)=U(\log A)U^*.
\]
Thus
\[
\Tr(U^*\rho U\log A)=\Tr(\rho\log A)
\]
for every positive definite $A$. Taking $A=e^h$ with $h$ self-adjoint gives
\[
\Tr\bigl((U^*\rho U-\rho)h\bigr)=0
\]
for every self-adjoint $h$. In particular, taking
\[
h:=U^*\rho U-\rho,
\]
we obtain
\[
\Tr\bigl((U^*\rho U-\rho)^2\bigr)=0.
\]
The left-hand side is the square of the Hilbert--Schmidt norm of
the self-adjoint matrix $U^*\rho U-\rho$. Hence
\[
U^*\rho U=\rho
\]
for every unitary $U$. Since every matrix is a linear combination
of unitaries, $\rho$ commutes with every matrix and is therefore a
scalar multiple of the identity. The condition $\Tr\rho=1$
gives $\rho=I/n$.
\end{proof}

Although $\Delta_\rho$ need not be unitarily invariant, both
$\Gamma^-_\rho$ and $\Gamma^+_\rho$ are unitarily invariant.

We use the following rearrangement inequality for traces of products
of Hermitian matrices (see \cite{Bhatia,Hiai}).

\begin{lemma}\label{lem:orbit_trace_extrema}
Let $X,Y\in M_n(\C)$ be Hermitian, and let
\[
x_1\ge \cdots \ge x_n,
\qquad
y_1\ge \cdots \ge y_n
\]
be their eigenvalues listed in decreasing order. Then
\[
\min_{U\in \mathcal U(n)}\Tr(XUYU^*)
=
\sum_{j=1}^n x_j y_{n+1-j},
\]
and
\[
\max_{U\in \mathcal U(n)}\Tr(XUYU^*)
=
\sum_{j=1}^n x_j y_j.
\]
For both extrema we may choose $U$ so that $X$ and $UYU^*$ are
diagonal in the same orthonormal basis. Pairing their eigenvalues in
opposite orders gives the minimum, and pairing them in the same order
gives the maximum.
\end{lemma}

\begin{proof}
Choose unitaries $V,W\in\mathcal U(n)$ such that
\[
 X=V^*\operatorname{diag}(x_1,\dots,x_n)V,
 \qquad
 Y=W^*\operatorname{diag}(y_1,\dots,y_n)W.
\]
As $U$ ranges over $\mathcal U(n)$, so does $Q:=VUW^*$.
Writing $Q=(q_{ij})$, we obtain
\[
 \Tr(XUYU^*)
 =\sum_{i,j=1}^n x_i y_j |q_{ij}|^2.
\]
The matrix $D_Q=(|q_{ij}|^2)_{i,j=1}^n$ is doubly stochastic. By the
Birkhoff--von Neumann theorem it is a convex combination of permutation
matrices. Hence the displayed trace is a convex combination of the numbers
\[
 \sum_{i=1}^n x_i y_{\pi(i)},
 \qquad \pi\in S_n.
\]
By the scalar rearrangement inequality, each such sum lies between
$\sum_{i=1}^n x_i y_{n+1-i}$ and $\sum_{i=1}^n x_i y_i$.
Taking $Q$ to be the permutation matrix that reverses the order of
the basis vectors gives the minimum. Taking $Q=I$ gives the maximum.
For background on majorization, see
\cite[Chapters~II and~III]{Bhatia} and
\cite[Proposition~4.1.1 and the following paragraph]{Hiai}.
\end{proof}

For positive definite $A$, the minimum and maximum of
$\Delta_{U\rho U^*}(A)$ over $\mathcal U(n)$ also follow from the
relative entropy inequalities of Zhang and Fei
\cite[Theorem~3.2]{ZhangFei}. Let $\rho$ be a density matrix and put
$X=U\rho U^*$ and $\sigma=A/\Tr A$. Then $\sigma$ is an invertible
density matrix. With natural logarithms and the convention $0\log 0=0$,
the relative entropy is
\[
 D(X\Vert\sigma)=\Tr(X\log X)-\Tr(X\log\sigma).
\]
Since $\Tr(X\log X)=\Tr(\rho\log\rho)$, we have
\[
 \log\Delta_X(A)=\Tr(\rho\log\rho)+\log\Tr A-D(X\Vert\sigma).
\]
Thus $\Delta_X(A)$ is smallest when $D(X\Vert\sigma)$ is largest,
and largest when $D(X\Vert\sigma)$ is smallest.

The density matrices that attain the two extrema for $A+\varepsilon I$
can be chosen independently of $\varepsilon>0$. This allows us to
include singular matrices.

\begin{theorem}\label{thm:orbit_envelope_matrix}
Let $A\in M_n(\C)$ be positive semidefinite, with eigenvalues
\[
0\le \lambda_1(A)\le \cdots \le \lambda_n(A),
\]
and let $\rho\in M_n(\C)$ be a density matrix with eigenvalues
\[
r_1\ge \cdots \ge r_n\ge 0,
\qquad
\sum_{j=1}^n r_j=1.
\]
Then
\begin{equation}\label{eq:orbit_density_inf}
\Gamma^-_{\rho}(A)
=
\lim_{\varepsilon\to 0^+}
\exp\!\left(\sum_{j=1}^n r_j\log(\lambda_j(A)+\varepsilon)\right),
\end{equation}
and
\begin{equation}\label{eq:orbit_density_sup}
\Gamma^+_{\rho}(A)
=
\lim_{\varepsilon\to 0^+}
\exp\!\left(\sum_{j=1}^n r_j\log(\lambda_{n+1-j}(A)+\varepsilon)\right).
\end{equation}
Both extrema are attained by density matrices in the unitary orbit
of $\rho$ that commute with $A$. If $A$ is positive definite, we may
set $\varepsilon=0$ in both expressions instead of taking limits.
\end{theorem}

\begin{proof}
Put
\[
D_r:=\operatorname{diag}(r_1,\dots,r_n),
\qquad
\Lambda:=\operatorname{diag}(\lambda_1(A),\dots,\lambda_n(A)).
\]
Choose a unitary $V\in\mathcal U(n)$ such that
\[
A=V^*\Lambda V.
\]
Since $\rho$ and $D_r$ have the same eigenvalues, they are unitarily
equivalent. Let $J$ be the permutation matrix defined by $Je_j=e_{n+1-j}$
for the standard basis vectors $e_j$, and put
\[
\rho_-:=V^*D_rV,
\qquad
\rho_+:=V^*JD_rJ^*V.
\]
Both matrices belong to the unitary orbit of $\rho$ and commute with $A$.

Suppose first that $A$ is positive definite. For every unitary $U$,
\[
\Delta_{U\rho U^*}(A)
=
\exp\!\bigl(\Tr(U\rho U^*\log A)\bigr).
\]
The eigenvalues of $\rho$ are $r_1\ge\cdots\ge r_n$, whereas those of
$\log A$ in decreasing order are
\[
\log\lambda_n(A)\ge\cdots\ge\log\lambda_1(A).
\]
Lemma~\ref{lem:orbit_trace_extrema} therefore gives the minimum and maximum
of the exponent as
\[
\sum_{j=1}^n r_j\log\lambda_j(A)
\quad\text{and}\quad
\sum_{j=1}^n r_j\log\lambda_{n+1-j}(A),
\]
respectively. The minimum is attained at $\rho_-$ and the maximum
at $\rho_+$.

For arbitrary $A\ge0$, apply these formulas to $A+\varepsilon I$.
Adding $\varepsilon I$ preserves the eigenvectors and the order of the
eigenvalues. Thus, for each $U\in\mathcal U(n)$ and every
$\varepsilon>0$,
\[
\Delta_{\rho_-}(A+\varepsilon I)
\le
\Delta_{U\rho U^*}(A+\varepsilon I)
\le
\Delta_{\rho_+}(A+\varepsilon I).
\]
Letting $\varepsilon\to0^+$ and using Definition~\ref{def:state_det} gives
\[
\Delta_{\rho_-}(A)
\le
\Delta_{U\rho U^*}(A)
\le
\Delta_{\rho_+}(A).
\]
Thus the same density matrices $\rho_-$ and $\rho_+$ attain the
minimum and maximum, respectively, for $A$ and for every
$A+\varepsilon I$ with $\varepsilon>0$. Evaluating the determinants
at $\rho_-$ and $\rho_+$ gives \eqref{eq:orbit_density_inf} and
\eqref{eq:orbit_density_sup}.
\end{proof}

For positive definite $A$, the map $U\mapsto\Delta_{U\rho U^*}(A)$
is continuous on the connected group $\mathcal U(n)$. Its range is
therefore an interval. If $A$ is singular, zero is an isolated point
of the range.

\begin{corollary}\label{cor:singular_orbit_range}
Let $A$ and $\rho$ be as in Theorem~\ref{thm:orbit_envelope_matrix},
with $d=\operatorname{rank}A<n$ and $r=\operatorname{rank}\rho$. Put
\[
 \mathcal V_\rho(A)=
 \{\Delta_{U\rho U^*}(A):U\in\mathcal U(n)\}.
\]
If $r>d$, then $\mathcal V_\rho(A)=\{0\}$. If $r\le d$, then
\[
 \mathcal V_\rho(A)=\{0\}\cup
 \left[\prod_{j=1}^r\lambda_{n-d+j}(A)^{r_j},\
       \prod_{j=1}^r\lambda_{n+1-j}(A)^{r_j}\right].
\]
\end{corollary}

\begin{proof}
Let $P$ denote the orthogonal projection onto $\ker A$. For
$X=U\rho U^*$, the scalar spectral measure $\mu_X^A$ has mass
\[
 \Tr(XP)=\Tr\bigl((PX^{1/2})^*PX^{1/2}\bigr)
\]
at zero. Since $A$ has only finitely many eigenvalues, $\Delta_X(A)>0$
if and only if $PX^{1/2}=0$, or equivalently
$\operatorname{ran}X\subseteq\operatorname{ran}A$. This is impossible
if $r>d$.

If $r\le d$, consider those $X$ for which
$\operatorname{ran}X\subseteq\operatorname{ran}A$.
Their restrictions to $\operatorname{ran}A$ form the unitary orbit of
the $d\times d$ diagonal matrix with entries $r_1,\ldots,r_r$ followed
by $d-r$ zeros. The restriction of $A$ to $\operatorname{ran}A$ is
positive definite, with eigenvalues $\lambda_{n-d+1}(A),\ldots,\lambda_n(A)$.
Theorem~\ref{thm:orbit_envelope_matrix} gives the two endpoints.
By continuity and the connectedness of $\mathcal U(d)$, every value
between them occurs. We obtain zero by choosing $U$ so that an
eigenvector of $X$ with positive eigenvalue belongs to $\ker A$.
\end{proof}

For instance, if $A=\operatorname{diag}(0,1)$ and $\rho$ has rank one,
then $\mathcal V_\rho(A)=\{0,1\}$.

\begin{corollary}\label{cor:gamma_s_semidefinite}
Let $A\in M_n(\C)$ be positive semidefinite with eigenvalues
$\lambda_1(A)\le\cdots\le\lambda_n(A)$, counted with multiplicity.
If $s=(s_1,\ldots,s_m)\in\Sigma_m$ and $m\le n$, then
\[
 \Gamma_s(A)
 =\lim_{\varepsilon\to0^+}
 \exp\left(\sum_{j=1}^m s_j\log(\lambda_j(A)+\varepsilon)\right)
 =\prod_{\{j:\,s_j>0\}}\lambda_j(A)^{s_j}.
\]
\end{corollary}

\begin{proof}
By Lemma~\ref{lem:s_equals_orbit}, $\Gamma_s(A)=\Gamma^-_{\rho_s}(A)$
for $\rho_s=\operatorname{diag}(s_1,\ldots,s_m,0,\ldots,0)$.
Theorem~\ref{thm:orbit_envelope_matrix} gives the first equality.
Omitting the zero weights before taking the limit gives the product,
which vanishes if $\lambda_j(A)=0$ for some $j$ with $s_j>0$.
\end{proof}

Thus the minimum is attained by pairing the weights in decreasing
order with the eigenvalues of $A$ in increasing order. Even for
positive definite $A$, a different pairing can change the product.

\begin{corollary}\label{cor:gamma_m_finite_dim}
Let $A$ be as in Corollary~\ref{cor:gamma_s_semidefinite}. For
$1\le m\le n$ we have
\begin{equation}\label{eq:gamma_m_formula}
 \Gamma_m(A)=\left(\prod_{j=1}^m\lambda_j(A)\right)^{1/m}.
\end{equation}
In particular,
\[
 \lambda_1(A)=\Gamma_1(A)\le\cdots\le\Gamma_n(A)=(\det A)^{1/n}.
\]
\end{corollary}

\begin{proof}
Take $s_j=1/m$ in Corollary~\ref{cor:gamma_s_semidefinite}.
For $m<n$, we have $\Gamma_m(A)\le\lambda_{m+1}(A)$ and hence
\[
 \Gamma_{m+1}(A)^{m+1}
 =\Gamma_m(A)^m\lambda_{m+1}(A)
 \ge\Gamma_m(A)^{m+1}.\qedhere
\]
\end{proof}

The functions $\Gamma_s$ and $\Gamma_m$ in
Corollaries~\ref{cor:gamma_s_semidefinite} and~\ref{cor:gamma_m_finite_dim}
are symmetric anti-norms. Bourin and Hiai list the eigenvalues in
decreasing order. To use their convention, append zeros to $s$ to
obtain a list of length $n$ and reverse the list. With these weights the geometric
mean in \cite[Examples~3.8 and~3.10]{BourinHiaiAntiNorms} is precisely $\Gamma_s$. Taking
$s=(1/m,\ldots,1/m)$ gives $\Gamma_m$.
In Example~3.8 Bourin and Hiai also express $\Gamma_m$ as the
minimum of $(\det A_P)^{1/m}$ over all rank-$m$ orthogonal projections
$P$.

In infinite dimensions a positive operator may have no eigenvalues.
We use spectral projections to obtain the corresponding product
formula. For a sequence of weight vectors, convergence to the minimum of the
essential spectrum holds for every positive invertible operator if and
only if the largest weight tends to zero.

\begin{proposition}\label{prop:s_zero_locus}
Let $H$ be a complex Hilbert space with $\dim H\ge m$, let
$s\in\Sigma_m$, and let $A\in\mathcal B(H)_+$. Then
\[
\Gamma_s(A)=0
\qquad\Longleftrightarrow\qquad
\inf\sigma(A)=0.
\]
In particular, if $H$ is infinite-dimensional and $A\in\mathcal K(H)_+$,
then $\Gamma_s(A)=0$.
If $\inf\sigma(A)=0$, the infimum defining $\Gamma_s(A)$ is attained
by a state in $\mathfrak S_s(H)$.
\end{proposition}

\begin{proof}
If $c:=\inf\sigma(A)>0$, then $A\ge cI$. Monotonicity and homogeneity give
\[
\Gamma_s(A)\ge\Gamma_s(cI)=c,
\]
so $\Gamma_s(A)$ cannot vanish.

Conversely, assume that $\inf\sigma(A)=0$.
Choose a unit vector $x_1$ with $\Delta_{x_1}(A)=0$ by Proposition~\ref{prop 4.4}, and complete
it to an orthonormal $m$-tuple. Since $s_1>0$, the first term of
\[
\sum_{j=1}^m s_j\langle\log(A+\varepsilon I)x_j,x_j\rangle
\]
tends to $-\infty$, while the remaining terms are bounded above
uniformly for $0<\varepsilon\leq1$. Hence $\Delta_{\omega_{s,\mathbf x}}(A)=0$.

If $H$ is infinite-dimensional and $A$ is compact, then
$0\in\sigma(A)$, so $\Gamma_s(A)=0$.
\end{proof}

\begin{remark}\label{rem:finite_rank_continuity}
For every $s\in\Sigma_m$ with $\dim H\geq m$, the function
$\Gamma_s$ is continuous in the operator norm on $\mathcal B(H)_+$.
At invertible operators this follows from
Proposition~\ref{prop:envelope_regularity}. At a noninvertible positive
operator, $\Gamma_s$ vanishes by Proposition~\ref{prop:s_zero_locus},
so continuity follows from upper semicontinuity and nonnegativity.

The infima over all states on $\A$ and over all states on a nonzero
quotient of $\A$ are $1$-Lipschitz functions of $a\in\A_+$.
By Propositions~\ref{prop:full_state_env} and~\ref{prop:quotient_infimum},
they are the minima of the respective spectra. The estimate follows
from the contractivity of the quotient map and the inequalities
\[
-\|a-b\|1\leq a-b\leq\|a-b\|1.
\]
\end{remark}

Let $E_A$ be the projection-valued spectral measure of $A\in\mathcal B(H)_+$. For
each integer $j$ with $1\le j\le\dim H$, set
\[
 a_j=a_j(A):=\inf\{t\ge0:\operatorname{rank}E_A([0,t])\ge j\}.
\]
In finite dimensions $a_j$ is the $j$th eigenvalue of $A$ in increasing
order, counted with multiplicity. In infinite dimensions the projection
$E_A([0,a_j])$ may have rank less than $j$.

\begin{proposition}\label{prop:weighted_cutoffs}
Let $\dim H\ge m$, $s\in\Sigma_m$ and $A\in\mathcal B(H)_+$. Write
$r=\#\{j:s_j>0\}$. Then
\[
 \Gamma_s(A)
 =\lim_{\varepsilon\to0^+}
 \exp\left(\sum_{j=1}^m s_j\log(a_j+\varepsilon)\right)
 =\prod_{j=1}^r a_j^{s_j}.
\]
If $A$ is invertible, the infimum is attained if and only if
$\operatorname{rank}E_A([0,a_r])\ge r$.
\end{proposition}

\begin{proof}
If $A$ is not invertible, then $a_1=0$ and $s_1>0$, so the formula
follows from Proposition~\ref{prop:s_zero_locus}.

Suppose that $A$ is invertible. Let $x_1,\ldots,x_m$ be orthonormal,
and let $b_1\le\cdots\le b_r$ be the eigenvalues of the compression of
$\log A$ to the span $F$ of $x_1,\ldots,x_r$. We claim that
$b_j\ge\log a_j$ for $1\le j\le r$. Otherwise choose $t$ with
$e^{b_j}<t<a_j$. Since $\operatorname{rank}E_A([0,t])<j$, the span
of the first $j$ eigenvectors of the compression contains a unit
vector $y$ in $E_A((t,\infty))H$. This gives
\[
 b_j\ge\langle(\log A)y,y\rangle\ge\log t>b_j.
\]
By Lemma~\ref{lem:orbit_trace_extrema} applied on $F$,
\[
 \sum_{j=1}^r s_j\langle(\log A)x_j,x_j\rangle
 \ge\sum_{j=1}^r s_j b_j
 \ge\sum_{j=1}^r s_j\log a_j.
\]

Conversely, for $\eta>0$ the spectral subspaces
$E_A([0,a_j+\eta])H$ are nested and the $j$th has dimension at least
$j$. We may therefore choose orthonormal vectors $x_1,\ldots,x_m$
successively with $x_j\in E_A([0,a_j+\eta])H$. Then
\[
 \sum_{j=1}^r s_j\langle(\log A)x_j,x_j\rangle
 \le\sum_{j=1}^r s_j\log(a_j+\eta).
\]
Letting $\eta$ tend to zero gives the formula.

If $\operatorname{rank}E_A([0,a_r])<r$, every $r$-dimensional
space $F$ contains a unit vector $y\in E_A((a_r,\infty))H$. Hence
$b_r\ge\langle(\log A)y,y\rangle>\log a_r$. Since $s_r>0$, the
infimum is not attained.

Suppose now that $\operatorname{rank}E_A([0,a_r])\ge r$. If
$a_j<a_r$, choose $t$ with $a_j<t<a_r$. The space $E_A([0,t])H$
has dimension less than $r$. Since the restriction of $A$ to this
space has finite spectrum, $E_A([0,a_j+\eta])=E_A([0,a_j])$ for all
sufficiently small $\eta>0$. Thus $\operatorname{rank}E_A([0,a_j])\ge j$.
For $a_j=a_r$ and $j\le r$ the same inequality follows from the
hypothesis. We can therefore choose orthonormal vectors
$x_j\in E_A([0,a_j])H$ for $1\le j\le r$ and complete them to an
orthonormal $m$-tuple. This tuple attains the infimum.
\end{proof}

For separable infinite-dimensional $H$ and invertible $A$, the
weighted formula is also a consequence of the results of Loreaux
and Patnaik on the $C$-numerical range
\cite[Proposition~5.6 and Theorem~5.7 in the arXiv version]{LoreauxPatnaik}.
Indeed, let $C$ be a density operator with positive eigenvalues
$s_1,\ldots,s_r$, counted with multiplicity. For $T=\log A$ we have
\[
 -\log\Gamma_s(A)=\sup_{U\ \mathrm{unitary}}\Tr(UCU^*(-T)).
\]
The unitary orbit of $C$ is closed in the trace norm. Indeed,
convergence in trace norm implies convergence in operator norm,
so any limit is positive and has the same singular values as $C$.
Since $C$ has finite rank, the limit is unitarily equivalent to $C$. Put
$\alpha=\inf\sigma_{\mathrm{ess}}(T)$. Applied to $-T$, the cited
results give
\[
 \log\Gamma_s(A)=\alpha-\sum_{j=1}^r s_j\mu_j((\alpha I-T)_+),
\]
where $\mu_j$ is the $j$th singular value in decreasing order, with zeros appended if necessary.
Here $(\alpha I-T)_+$ is compact since its image in the Calkin
algebra is zero. The eigenvalues of $T$ below $\alpha$, counted with multiplicity,
are the numbers $\log a_j$ for which $\log a_j<\alpha$, listed in
increasing order. Indeed,
$E_T((-\infty,\alpha-\eta])$ has finite rank and
$E_T((-\infty,\alpha+\eta])$ has infinite rank for every $\eta>0$,
as shown in the proof of Proposition~\ref{prop:rank_limit_essential} below. Hence $\alpha-\mu_j((\alpha I-T)_+)=\log a_j$.
The criterion for attainment in \cite{LoreauxPatnaik} is
$\operatorname{rank}E_T((-\infty,\alpha])\ge r$. If
$\log a_r<\alpha$, this condition and the one in
Proposition~\ref{prop:weighted_cutoffs} are both satisfied.
If $\log a_r=\alpha$, the two conditions coincide.

The largest weight $s_1$ determines the optimal H\"older exponent
of $\Gamma_s$ on the order interval $[0,MI]$.

\begin{proposition}\label{prop:weighted_holder}
Let $\dim H\ge m$, $s\in\Sigma_m$ and $p=s_1$. For $M>0$ and
$0\le A,B\le MI$ we have
\[
 |\Gamma_s(A)-\Gamma_s(B)|\le M^{1-p}\|A-B\|^p.
\]
For each $0<\delta\le M$ equality holds for some $A,B$ with
$\|A-B\|=\delta$. In particular, the exponent $p$ and the constant
$M^{1-p}$ are best possible.
\end{proposition}

\begin{proof}
Assume that $\Gamma_s(A)\le\Gamma_s(B)$ and put $b=\inf\sigma(B)$
and $\delta=\|A-B\|$. We may suppose $\delta>0$.
Let $a_j(B)$ denote the numbers defined before
Proposition~\ref{prop:weighted_cutoffs} for the operator $B$.
Since $a_1(B)=b$, $a_j(B)\le M$ for every $j$ and $s_1=p$,
the product formula gives
\[
 \Gamma_s(B)\le b^p M^{1-p}.
\]
If $b\le\delta$, this proves the estimate. If $\delta<b$, then
\[
 A\ge B-\delta I\ge (1-\delta/b)B.
\]
By monotonicity and homogeneity,
\[
 \Gamma_s(B)-\Gamma_s(A)\le\frac{\delta}{b}\Gamma_s(B)
 \le M^{1-p}\delta^p\left(\frac{\delta}{b}\right)^{1-p}
 \le M^{1-p}\delta^p.
\]
Finally, for a rank-one orthogonal projection $P$ take $A=M(I-P)$
and $B=A+\delta P$, where $0<\delta\le M$. By
Proposition~\ref{prop:weighted_cutoffs},
$\Gamma_s(A)=0$ and $\Gamma_s(B)=\delta^p M^{1-p}$. This proves
sharpness for each $\delta$ and excludes any larger exponent
by letting $\delta$ tend to zero.
\end{proof}

\begin{example}\label{ex:noncollapse_infinite_dim}
Let $H$ be infinite-dimensional, let $P$ be a rank-one orthogonal projection, and let
\[
A=P+M(I-P),
\qquad M>1.
\]

Since $a_1=1$ and $a_j=M$ for every $j\ge2$,
Proposition~\ref{prop:weighted_cutoffs} gives
\[
 \Gamma_s(A)=M^{1-s_1},\qquad s=(s_1,\ldots,s_m)\in\Sigma_m.
\]
The infimum is attained by any orthonormal $m$-tuple
$(x_1,\ldots,x_m)$ with $x_1\in\operatorname{ran}P$.

In particular,
\[
\Gamma_m(A)=M^{(m-1)/m}.
\]
Thus $\Gamma_s(A)>\inf\sigma(A)=1$ whenever $s_1<1$.\hfill{$\Box$}
\end{example}

\begin{proposition}\label{prop:rank_limit_essential}
Let $H$ be an infinite-dimensional complex Hilbert space and let
$A\in\mathcal B(H)_+$. Then
\[
\Gamma_m(A)\leq\Gamma_{m+1}(A)\qquad(m\geq1).
\]
If $A$ is invertible, then
\[
\lim_{m\to\infty}\Gamma_m(A)=\inf\sigma_{\mathrm{ess}}(A).
\]
If $A$ is not invertible, then $\Gamma_m(A)=0$ for every $m$.

More generally, let $s^{(k)}\in\Sigma_{m_k}$ for $k\ge1$.
The identity
\[
 \lim_{k\to\infty}\Gamma_{s^{(k)}}(A)=\inf\sigma_{\mathrm{ess}}(A)
\]
holds for every positive invertible $A\in\mathcal B(H)$ if and
only if $\lim_{k\to\infty}s^{(k)}_1=0$.
\end{proposition}

\begin{proof}
By Proposition~\ref{prop:weighted_cutoffs},
$\Gamma_m(A)=(a_1\cdots a_m)^{1/m}$. Since the $a_j$ are
nondecreasing, so are the $\Gamma_m(A)$, by the argument in
Corollary~\ref{cor:gamma_m_finite_dim}. If $A$ is not invertible,
then $a_1=0$ and all these products vanish.

Suppose that $A$ is invertible. Let $T=\log A$, let $\pi$ denote
the Calkin quotient map and put $\alpha=\inf\sigma(\pi(T))$.
For every $\delta>0$,
\[
 N_\delta:=\operatorname{rank}E_T((-\infty,\alpha-\delta])<\infty,
 \qquad
 \operatorname{rank}E_T((-\infty,\alpha+\delta])=\infty.
\]
Indeed, $(\alpha I-T)_+$ is compact since its image under $\pi$ is
zero. On the first spectral subspace it is bounded below by
$\delta I$. If the second projection had finite rank, then
$((\alpha+\delta)I-T)_+$ would have finite rank as well, giving
$\pi(T)\ge(\alpha+\delta)1$, a contradiction.

Since $E_T((-\infty,t])=E_A([0,e^t])$, it follows that
$\log a_j\le\alpha$ for every $j$ and $\log a_j\ge\alpha-\delta$
for $j>N_\delta$. Thus, for $s\in\Sigma_m$,
\[
 0\le\alpha-\log\Gamma_s(A)
 =\sum_{j=1}^m s_j(\alpha-\log a_j)
 \le\delta+N_\delta s_1(\alpha-\inf\sigma(T)).
\]
If $s_1^{(k)}\to0$, we let $k\to\infty$ and then $\delta\to0^+$.
Since $\pi(T)=\log\pi(A)$, this gives
$\Gamma_{s^{(k)}}(A)\to e^\alpha=\inf\sigma_{\mathrm{ess}}(A)$.
Equal weights give the asserted limit for $\Gamma_m(A)$.

Conversely, for the operator in Example~\ref{ex:noncollapse_infinite_dim},
$\sigma_{\mathrm{ess}}(A)=\{M\}$ and
$\Gamma_{s^{(k)}}(A)=M^{1-s_1^{(k)}}$. Since $M>1$, convergence to
$M$ implies $s_1^{(k)}\to0$.
\end{proof}

\begin{example}\label{ex:rank_limit_singular}
The limit formula in Proposition~\ref{prop:rank_limit_essential}
can fail when $A$ is not invertible. Let $P$ be a rank-one orthogonal
projection on an infinite-dimensional Hilbert space and put $A=I-P$.
Then $\Gamma_m(A)=0$ for every $m$, whereas
$\inf\sigma_{\mathrm{ess}}(A)=1$. For $\varepsilon>0$ we have
\[
\Gamma_m(A+\varepsilon I)
=\bigl[\varepsilon(1+\varepsilon)^{m-1}\bigr]^{1/m}.
\]
Indeed, put $M=(1+\varepsilon)/\varepsilon$.
Since
\[
 A+\varepsilon I=\varepsilon\bigl(P+M(I-P)\bigr),
\]
the formula follows from homogeneity and
Example~\ref{ex:noncollapse_infinite_dim}.
Hence
\[
\lim_{\varepsilon\to 0^+}\lim_{m\to\infty}
\Gamma_m(A+\varepsilon I)=1,
\qquad
\lim_{m\to\infty}\lim_{\varepsilon\to 0^+}
\Gamma_m(A+\varepsilon I)=0.
\tag*{\hfill{$\Box$}}
\]
\end{example}

For equal weights, we compare the state determinant with the
normalized determinant of the compression $A_P=PAP|_{PH}$, as in
Corollary~\ref{cor:compression}.

\begin{mainthmA}\label{main:A}
\MainA
\end{mainthmA}

\begin{proof}[Proof of Theorem~\ref{main:A}]
The left inequality follows from the definition of $\Gamma_n$.
Corollary~\ref{cor:compression} gives the right inequality and its
equality criterion. Every orthonormal $n$-tuple
determines the orthogonal projection onto its span, and every
rank-$n$ orthogonal projection arises in this way. For equal
weights the corresponding density operator is $P/n$. Thus
Proposition~\ref{prop:weighted_cutoffs} gives
\[
 \left(\prod_{j=1}^n a_j\right)^{1/n}
 =\Gamma_n(A)=\inf_{\operatorname{rank}P=n}\Delta_{P/n}(A)
 \le\inf_{\operatorname{rank}P=n}(\det A_P)^{1/n}.
\]
For $\eta>0$ choose orthonormal vectors
$x_j\in E_A([0,a_j+\eta])H$, $1\le j\le n$, as in the proof of
Proposition~\ref{prop:weighted_cutoffs}. For the projection $P$
onto their span, Hadamard's inequality gives
\[
 \det A_P\le\prod_{j=1}^n\langle Ax_j,x_j\rangle
 \le\prod_{j=1}^n(a_j+\eta).
\]
Letting $\eta$ tend to zero proves equality of the infima.

If $A$ is not invertible, Proposition~\ref{prop:s_zero_locus}
gives $\Gamma_n(A)=0$ and a rank-$n$ projection $P$ for which
$\Delta_{P/n}(A)=0$. The compression $A_P$ is singular if and only
if $PH$ contains a unit vector $x$
with $\|A^{1/2}x\|^2=\langle Ax,x\rangle=0$. Such a subspace of
dimension $n$ exists precisely when $\ker A\ne\{0\}$.

Suppose that $A$ is invertible and let $P$ be any orthogonal
projection of rank $n$. Put $b=a_n$, $T=\log A$ and
$c=\log b$. The projection $E_A([0,b))$ has rank less than $n$.
Indeed, its range is the closed span of the nested subspaces
$E_A([0,t])H$, $0\le t<b$, all of dimension at most $n-1$.
The eigenvalues of $A$ on this range are precisely the $a_j<b$,
counted with multiplicity. Consequently,
\[
 \Tr((cI-T)_+)=\sum_{j=1}^n(c-\log a_j).
\]
Writing $T-cI$ as the difference of its positive and negative parts
gives
\begin{align*}
 n\log\Delta_{P/n}(A)-\sum_{j=1}^n\log a_j
 &=\Tr\bigl(P(T-cI)_+P\bigr)\\
 &\quad+\Tr\bigl((I-P)(cI-T)_+(I-P)\bigr).
\end{align*}
Both terms are finite and nonnegative. The first vanishes precisely
when $(T-cI)_+^{1/2}P=0$, and the second precisely when
$(cI-T)_+^{1/2}(I-P)=0$. Thus $P$ minimizes the state determinant
if and only if
\[
 E_A([0,b))\le P\le E_A([0,b]).
\]
Such a projection of rank $n$ exists exactly when
$\operatorname{rank}E_A([0,b])\ge n$. The range of any such projection
$P$ is the orthogonal sum of $E_A([0,b))H$ and a subspace of the
$b$-eigenspace. Thus $P$ commutes with $A$. By
Corollary~\ref{cor:compression},
$(\det A_P)^{1/n}=\Delta_{P/n}(A)=\Gamma_n(A)$.
Conversely, if $P$ minimizes the normalized determinant of the
compression, then
\[
 \Gamma_n(A)\le\Delta_{P/n}(A)\le(\det A_P)^{1/n}=\Gamma_n(A).
\]
The assertion about the limit follows from
Proposition~\ref{prop:rank_limit_essential}.
\end{proof}

Let $A$ be multiplication by $1+t$ on $L^2(0,1)$. Then $a_n=1$
and $E_A([0,1])=0$, so neither infimum is attained. If $A$ is
multiplication by $t$ on the same space, then $a_n=0$ and
$E_A(\{0\})=0$. In this case the infimum of $\Delta_{P/n}(A)$ is
attained, whereas that of $(\det A_P)^{1/n}$ is not.

\section{State determinants of Toeplitz operators}\label{Toeplitz}

For a Toeplitz operator on $H^2(\T)$ we consider the state determinant
associated with the first $n$ monomials. We compare it with the infimum
over all orthonormal $n$-tuples in Section~\ref{sec:orbits} and with
the normalized Toeplitz determinant $D_n(f)^{1/n}$.

Let $m$ be normalized Lebesgue measure on $\T$ and write
$$
  g_k=\int_{\T}g(z)\overline{z}^{\,k}\,dm(z),\qquad k\in\Z,
$$
for the Fourier coefficients of $g\in L^1(\T)$. The functions
$e_j(z)=z^j$, $j\ge0$, form an orthonormal basis of the Hardy space
$H^2=H^2(\T)=\{g\in L^2(\T):g_k=0\text{ for }k<0\}$.
Let $P_+$ denote the orthogonal projection of $L^2(\T)$ onto $H^2$.
For $f\in L^\infty(\T)$, the Toeplitz operator with symbol $f$ is
$T(f)g=P_+(fg)$, $g\in H^2$. Throughout this section, we assume that
$f\ge0$ almost everywhere and $m(\{f>0\})>0$.

Let $P_n$ be the orthogonal projection onto
$\operatorname{span}\{e_0,\ldots,e_{n-1}\}$.
For $A=T(f)$, let $T_n(f):=P_n A P_n|_{P_nH^2}$ and consider
\begin{align}
  C_n(f)&:=n\log\Delta_{P_n/n}(A)
   =\lim_{\varepsilon\to 0^+}
     \Tr\bigl(P_n\log(A+\varepsilon I)P_n\bigr),
       \label{e:toeplitz-C}\\
  D_n(f)&{}:=\det T_n(f)=\det(f_{j-k})_{j,k=0}^{n-1}.
       \notag
\end{align}
The second equality in \eqref{e:toeplitz-C} follows from
\eqref{e:finite-rank-trace} with $P=P_n$. Since a nonzero analytic
polynomial $g$ has only finitely many zeros,
$\langle Ag,g\rangle=\int_{\T}f|g|^2\,dm>0$. Hence $T_n(f)$ is
positive definite and $\log D_n(f)=\Tr\log T_n(f)$. In $C_n(f)$
we take the logarithm of $A+\varepsilon I$ before compression,
whereas in $\log D_n(f)$ we take the logarithm after compression.

By Proposition~\ref{prop:normal_average},
\begin{equation}\label{e:toeplitz-d}
    C_n(f)=\sum_{j=0}^{n-1}d_j(f)\qquad {\rm where}\quad 
    d_j(f):=\log\Delta_{e_j}(A)
    =\lim_{\varepsilon\to 0^+}\langle\log(A+\varepsilon I)e_j,e_j\rangle.
\end{equation}
Thus $d_j(f)$ is the logarithmic moment of the scalar spectral measure
$\mu_{e_j}^{T(f)}$. Traces of diagonal blocks of operator logarithms also occur
in the spatial decomposition of vibrational entropy
\cite[arXiv:1810.11643, (2.17)--(2.19)]{BDO}.

Write $\ell(f)=\int_{\T}\log f\,dm$, allowing $\ell(f)=-\infty$.

\begin{lemma}\label{lem:toeplitz-coordinate}
For every $j\ge0$, $d_j(f)$ is finite, even if $f$ vanishes on a set
of positive measure. Moreover, $T(f)$ is one-to-one and
$\Delta_p(T(f))>0$ for every analytic polynomial $p$ of norm one.
\end{lemma}

\begin{proof}
For $t>0$, let $M_{f+t}$ denote multiplication by $f+t$ on
$L^2(\T)$. Applying Jensen's operator inequality
\cite[arXiv:math/0204049, Theorem~2.1]{HP} to the operator convex
function $-\log$ and the compression of $M_{f+t}$ to $H^2$ gives
\begin{equation}\label{e:toeplitz-jensen}
    T(\log(f+t))\le\log(A+tI),\qquad t>0.
\end{equation}
Taking the $j$th diagonal entry and letting $t$ tend to zero
from above, we obtain by monotone convergence and the bound
$A\le\|f\|_\infty I$
$$
    \ell(f)\le d_j(f)\le\log\|f\|_\infty.
$$
Hence $d_j(f)$ is finite if $\log f\in L^1(\T)$.

To include the case $\ell(f)=-\infty$, we estimate
$\langle(A+tI)^{-1}e_j,e_j\rangle$ for small $t>0$. For related resolvent formulas, see Sobolev and Yafaev \cite[Section~1.2, Proposition~1.3, (1.15)]{SY}. Choose $a>0$ so that $E=\{f\ge a\}$ has positive measure and put $\beta=m(E)/3$. For $|w|=1/2$, the Poisson kernel $K_w(z)=(1-|w|^2)/|z-w|^2$ satisfies $1/3\le K_w\le3$ on $\T$. Thus
$$
    \int_{\T}K_w\log(f+t)\,dm\ge\log t+\beta\log(1+a/t)\ge (1-\beta)\log t+\beta\log a .
$$
For a nonzero analytic polynomial $g$, $\log|g|^2$ is integrable on $\T$, since $g$ has only finitely many zeros there, each of finite order. Subharmonicity of $\log|g|^2$
and Jensen's inequality give
\begin{align*}
    |g(w)|^2&\le \exp\left(\int_{\T}K_w\log|g|^2\,dm\right)\\
    &\le \exp\left(-\int_{\T}K_w\log(f+t)\,dm\right)\int_{\T}K_w(f+t)|g|^2\,dm\\
    &\le 3a^{-\beta}t^{\beta-1}\langle(A+tI)g,g\rangle.
\end{align*}
Cauchy's estimate for the coefficient $g_j$ on $|w|=1/2$ and
the density of the analytic polynomials in $H^2$ give
$$
    |\langle g,e_j\rangle|^2\le 3\cdot4^j a^{-\beta}t^{\beta-1}\langle(A+tI)g,g\rangle,
    \qquad g\in H^2.
$$
Taking $g=(A+tI)^{-1}e_j$ and dividing by
$\langle(A+tI)^{-1}e_j,e_j\rangle>0$, we obtain
$$
    \langle(A+tI)^{-1}e_j,e_j\rangle\le 3\cdot4^j a^{-\beta}t^{\beta-1}.
$$
The left side is the derivative of $\langle\log(A+tI)e_j,e_j\rangle$. Since the right side is integrable on $(0,1)$, the limit in \eqref{e:toeplitz-d} is finite.

If $\ker A\ne\{0\}$, some $e_j$ has a nonzero projection onto $\ker A$.
Then $\mu_{e_j}^A(\{0\})>0$, so $d_j(f)=-\infty$ by
\eqref{eq:state_measure_log}, a contradiction.
Let $p$ be an analytic polynomial of norm one. Choose $N>\deg p$
and complete $p_1=p$ to an orthonormal basis $p_1,\ldots,p_N$ of $P_NH^2$.
By \eqref{eq:normal_average_formula},
\[
 C_N(f)=\sum_{j=1}^N\log\Delta_{p_j}(A).
\]
Since $C_N(f)$ is finite and each summand is bounded above by
$\log\|f\|_\infty$, we have $\Delta_p(A)>0$.\qedhere

\end{proof}

We now characterize the normal states for which every nonzero positive Toeplitz operator has a positive state determinant and as a consequence obtain a new characterization of the Dirichlet space $\mathcal D$.

\begin{mainthmD}\label{main:D}
\MainD
\end{mainthmD}

\begin{proof}[Proof of Theorem~\ref{main:D}]
We first prove \textup{(i)}$\Rightarrow$\textup{(ii)}.
Let $p(z)=\sum_{j=0}^\infty c_jz^j$ be a unit vector in $H^2$.

Put $A=T(f)$. Integrating the derivative of
$\langle\log(A+tI)p,p\rangle$ from $\varepsilon$ to $1$ and letting
$\varepsilon\to0^+$ gives
\[
 \int_0^1\langle(A+tI)^{-1}p,p\rangle\,dt
 =\langle\log(A+I)p,p\rangle-\log\Delta_p(A).
\]
Let $a$ and $\beta$ be as in the proof of
Lemma~\ref{lem:toeplitz-coordinate} and set $P_0=0$. For $u\ge0$ put
\[
 t=e^{-u},\qquad B(u)=t(A+tI)^{-1},\qquad
 N=\left\lfloor\frac{\beta u}{2\log4}\right\rfloor.
\]
Since $0\le B(u)\le I$, the estimate for the
diagonal entries of the resolvent gives
\begin{align*}
 \|P_NB(u)P_N\|
 &\le\Tr(P_NB(u)P_N)
 \le 3a^{-\beta}e^{-\beta u}\sum_{j=0}^{N-1}4^j\\
 &=a^{-\beta}e^{-\beta u}(4^N-1)
 \le a^{-\beta}e^{-\beta u/2}.
\end{align*}
Writing $p=P_Np+(I-P_N)p$, we obtain
\begin{align*}
 \langle B(u)p,p\rangle
 &\le 2\|B(u)^{1/2}P_Np\|^2+2\|B(u)^{1/2}(I-P_N)p\|^2\\
 &\le 2a^{-\beta}e^{-\beta u/2}+2\sum_{j\ge N}|c_j|^2.
\end{align*}
Since $N\le j$ precisely when $u<2(j+1)\log4/\beta$, Tonelli's
theorem gives
\begin{align*}
 \int_0^1\langle(A+tI)^{-1}p,p\rangle\,dt
 &=\int_0^\infty\langle B(u)p,p\rangle\,du\\
 &\le\frac{4a^{-\beta}}{\beta}
   +\frac{4\log4}{\beta}\sum_{j=0}^\infty(j+1)|c_j|^2.
\end{align*}

Write $\rho=\sum_r s_r P_{p_r}$ as in Proposition~\ref{prop:normal_average}. Applying the preceding estimate to $p_r$, multiplying by $s_r$ and summing, we obtain by \eqref{eq:normal_average_formula} and Tonelli's theorem
$$
    \Tr(\rho\log(A+I))-\log\Delta_\rho(A)
    \le\frac{4a^{-\beta}}{\beta}+\frac{4\log4}{\beta}
    \sum_{j=0}^\infty(j+1)\langle\rho e_j,e_j\rangle.
$$
Thus, \textup{(i)} implies \textup{(ii)}, and \textup{(ii)} clearly implies \textup{(iii)}.

To prove that \textup{(iii)} implies \textup{(i)}, let $A_j=T(\chi_{E_j})$ on $H^2(\T)$ for $i=1,2$ and $Q_k=I-P_k$ on $H^2(\T)$ for $k\ge0$, where $P_0=0$. For $N\ge1$, define the operator $W_N$ on $H^2(\T)$ by
$$
    W_N=2^{-N}\sum_{k=0}^N\binom Nk Q_k.
$$
Since $P_N-P_k$ is the orthogonal projection onto the span of $e_k,\ldots,e_{N-1}$ for $0\le k<N$, we have $0\le Q_N\le Q_k\le I$ for $0\le k\le N$ and hence $Q_N\le W_N\le I$.

For each fixed $k\ge0$, we have
$$
    Q_k=\lim_{M\to\infty}(P_{M+k}-P_k)
$$
in the strong operator topology on $H^2(\T)$. For $g_1,g_2\in H^2(\T)$ and $M\ge1$, we obtain
$$
\begin{aligned}
    \langle(P_{M+k}-P_k)A_1g_1,A_2g_2\rangle
    &=\sum_{j=k}^{M+k-1}
    \langle A_1g_1,e_j\rangle
    \overline{\langle A_2g_2,e_j\rangle}\\
    &=\int_{E_2}\int_{E_1}\sum_{j=k}^{M+k-1}(z\bar w)^j
    g_1(w)\overline{g_2(z)}\,dm(w)\,dm(z).
\end{aligned}
$$
Consequently,
$$
    \langle W_NA_1g_1,A_2g_2\rangle
    =\lim_{M\to\infty}\int_{E_2}\int_{E_1}
    K_{N,M}(z,w)g_1(w)\overline{g_2(z)}\,dm(w)\,dm(z),
$$
where, for $z\in E_2$ and $w\in E_1$, the binomial theorem gives
$$
    K_{N,M}(z,w)=2^{-N}\sum_{k=0}^N\binom Nk
    \sum_{j=k}^{M+k-1}(z\bar w)^j
    =2^{-N}\sum_{k=0}^N\binom Nk(z\bar w)^k\frac{1-(z\bar w)^M}{1-z\bar w}
    =\left(\frac{1+z\bar w}{2}\right)^N
    \frac{1-(z\bar w)^M}{1-z\bar w}.
$$
Since $E_1$ and $E_2$ are disjoint compact subsets of $\T$,
$$
    \inf_{z\in E_2,\,w\in E_1}|1-z\bar w|>0
    \quad{\rm and}\quad
    \sup_{z\in E_2,\,w\in E_1}
    \left|\frac{1+z\bar w}{2}\right|<1.
$$
Thus, there exist $C>0$ and $0<q<1$, independent of $M$ and $N$,
such that
$$
    |K_{N,M}(z,w)|\le Cq^N
$$
for $z\in E_2$ and $w\in E_1$.
By the Cauchy--Schwarz inequality and $m(E_i)\le1$, we conclude that
$$
    |\langle W_NA_1g_1,A_2g_2\rangle|
    \le Cq^N\|g_1\|_{L^2(E_1)}\|g_2\|_{L^2(E_2)}.
$$

Fix $p\in H^2(\T)$ and $t\ge Cq^N$. Since $A_i$ is a positive operator on $H^2(\T)$, $A_j+tI$ is invertible on $H^2(\T)$. Put $g_j=(A_j+tI)^{-1}p$ and $u_j=A_jg_j$ for $j=1,2$. Expanding
$$
    \langle W_N(p-u_1-u_2),p-u_1 -u_2\rangle\ge0,
$$
we obtain
$$
    \langle W_Np,p\rangle
    \le\sum_{j=1}^2\langle W_N(p-u_j),p-u_j\rangle
    +2\operatorname{Re}\langle W_Nu_1,u_2\rangle.
$$
Since $W_N\le I$, $p-u_j=tg_j$ and $\|g_j\|_{L^2(E_j)}^2=\langle A_ig_i,g_i\rangle$,
the preceding estimates give
$$
\begin{aligned}
 \langle Q_Np,p\rangle
 &\le\langle W_Np,p\rangle
 \le\sum_{i=1}^2t^2\|g_i\|^2
 +2Cq^N\|g_1\|_{L^2(E_1)}\|g_2\|_{L^2(E_2)}\\
 &\le\sum_{i=1}^2
 \bigl(t^2\|g_i\|^2+t\langle A_ig_i,g_i\rangle\bigr)
 =t\sum_{i=1}^2\langle(A_i+tI)g_i,g_i\rangle
 =t\sum_{i=1}^2\langle(A_i+tI)^{-1}p,p\rangle.
\end{aligned}
$$
Hence, on $H^2(\T)$,
$$
    Q_N\le t\sum_{i=1}^2(A_i+tI)^{-1},
    \qquad t\ge Cq^N.
$$

Applying the state $B\mapsto\Tr(\rho B)$ on $\mathcal B(H^2(\T))$, integrating with respect to $dt/t$ over $[Cq^N,Cq^{N-1}]$ and summing over $N\ge1$, we get
$$
    \log(1/q)\sum_{N=1}^\infty\Tr(\rho Q_N)
    \le\sum_{i=1}^2\int_0^C \Tr\bigl(\rho(A_i+tI)^{-1}\bigr)\,dt
    =\sum_{i=1}^2\bigl(\Tr(\rho\log(A_i+CI))-\log\Delta_\rho(A_i)\bigr).
$$
The last equality follows by integrating first over $[\epsilon,C]$ and then letting $\epsilon\to0$. The right-hand side is finite by \textup{(iii)}. Finally, since $\Tr(\rho Q_0)=1$, Tonelli's theorem gives
$$
    \sum_{j=0}^\infty(j+1)\langle\rho e_j,e_j\rangle
    =\sum_{N=0}^\infty\sum_{j=N}^\infty\langle\rho e_j,e_j\rangle
    =\sum_{N=0}^\infty\Tr(\rho Q_N)<\infty.
$$
This proves \textup{(i)}.

To prove the final assertion, we show that there exists a unit vector $p\in H^2(\T)\setminus\mathcal D$ such that $\Delta_p(A)>0$. Let $A=T(f)$ be nonzeor and positive. Every unit vector $p=Au\in\operatorname{ran}A$ satisfies $\Delta_p(A)>0$ by the first displayed identity in this proof since
$$
    \langle(A+tI)^{-1}p,p\rangle
    =\langle A^2(A+tI)^{-1}u,u\rangle
    \le\langle Au,u\rangle,\qquad t>0.
$$
Assume that $\operatorname{ran}A\subset\mathcal D$. Since the inclusion $\mathcal D\hookrightarrow H^2(\T)$ is continuous, the closed graph theorem implies that
$A\colon H^2(\T)\to\mathcal D$ is bounded. However,
$$
    \|Ae_j\|_{\mathcal D}^2
    \ge(j+1)|\langle Ae_j,e_j\rangle|^2
    =(j+1)\left(\int_{\T}f\,dm\right)^2\to\infty
$$
as $j\to\infty$, which is a contradiction.
\end{proof}

The weight $j+1$ in condition \textup{(i)} of Theorem~\ref{main:D} cannot be replaced by $(j+1)^\alpha$ for any $\alpha<1$ as seen in the following consequence.

\begin{corollary}\label{prop:dirichlet-vectors}
Let $E_1=\{z\in\T:\operatorname{Re}z\le0\}$. There is a unit vector $p(z)=\sum_{j=0}^\infty c_jz^j$ in $H^2(\T)$ such that $\Delta_p(T(\chi_{E_1}))=0$ and
$$
    \sum_{j=0}^\infty (j+1)^\alpha|c_j|^2<\infty
    \quad\text{for every }\alpha<1.
$$
\end{corollary}

\begin{proof}
Put $E_2=\{e^{it}:|t|\le\pi/4\}$ and $g=T(\chi_{E_2})1$, where $T(\chi_{E_2})$ acts on $H^2(\T)$. Then
$$
    g_0=\tfrac14,\qquad
    g_j=\frac{\sin(j\pi/4)}{\pi j},\qquad 
    j\ge 1.
$$
Since $|g_j|\le1/(\pi j)$ for $j\ge1$, we have
$$
    \sum_{j=0}^\infty(j+1)^\alpha|g_j|^2<\infty
    \quad\text{for every }\alpha<1.
$$
On the other hand, $|\sin(j\pi/4)|^2=1/2$ for every odd $j$, so
$$
    \sum_{j=0}^\infty(j+1)|g_j|^2=\infty.
$$
Thus, $p=g/\|g\|$ satisfies the stated summability condition but does not belong to $\mathcal D$. Since $p\in\operatorname{ran}T(\chi_{E_2})$, the last part of the proof of Theorem~\ref{main:D} gives $\Delta_p(T(\chi_{E_2}))>0$. Because $E_1$ and $E_2$ are disjoint compact subsets of $\T$ of positive measure, Theorem~\ref{main:D} now implies that $\Delta_p(T(\chi_{E_1}))=0$.
\end{proof}

We now return to the first $n$ monomials and compare
$C_n(f)$ with $\log D_n(f)$ and $\log D_{2n}(f)$.

\begin{proposition}\label{prop:toeplitz-comparison}
For every $n\ge1$,
\begin{equation}\label{e:basic-bound}
    n\ell(f)\le C_n(f)\le\log D_n(f).
\end{equation}
We also have $2C_n(f)\le\log D_{2n}(f)$. Equality in any of
these three inequalities holds if and only if $f$ is constant almost
everywhere. In particular,
if $\log f\in L^1(\T)$, then
\begin{equation}\label{e:half-bound}
    0\le C_n(f)-n\ell(f)\le\frac12\bigl(\log D_{2n}(f)-2n\ell(f)\bigr).
\end{equation}
\end{proposition}

\begin{proof}
The lower bound follows from \eqref{e:toeplitz-jensen} and the upper
bound from Corollary~\ref{cor:compression}. By the equality criterion
in that corollary, equality on the right implies
$T(f)e_{n-1}\in P_nH^2$. Thus $f_k=0$ for every $k>0$. Since
$f_{-k}=\overline{f_k}$, $f$ is constant almost everywhere.
For a constant symbol all three inequalities are equalities.

Apply Jensen's operator inequality for the logarithm to the compression
of $A+\varepsilon I$ to $P_NH^2$. Letting $\varepsilon\to 0^+$ gives
$$
    d_j(f)\le\langle\log T_N(f)e_j,e_j\rangle,\qquad 0\le j<N.
$$
The Hermitian Toeplitz matrix $T_N(f)$ commutes with the conjugation
$$
    (x_0,\ldots,x_{N-1})\mapsto(\overline{x}_{N-1},\ldots,\overline{x}_0).
$$
Its logarithm has the same symmetry, so its $j$th and $(N-1-j)$th diagonal entries agree. Taking $N=2n$, we obtain
$$
    \log D_{2n}(f)=2\sum_{j=0}^{n-1}\langle\log T_{2n}(f)e_j,e_j\rangle\ge 2C_n(f).
$$
When $\ell(f)$ is finite, subtracting $2n\ell(f)$ from both sides
and dividing by two gives the upper bound in \eqref{e:half-bound}.

It remains to determine when equality holds in the lower bound in
\eqref{e:basic-bound} and in $2C_n(f)\le\log D_{2n}(f)$. Let $B$ be
a bounded positive operator and let $T$ be its compression to a closed
subspace $F$. For a unit vector $e\in F$ and $t>0$, put $y=(T+tI)^{-1}e$.
Since $\langle(B+tI)y,y\rangle=\langle e,y\rangle$, expanding the square gives
\[
 \langle(B+tI)^{-1}e,e\rangle-\langle y,e\rangle
 =\|(B+tI)^{-1/2}(e-(B+tI)y)\|^2.
\]
The integral of either side from $\varepsilon>0$ to infinity equals
\[
 \langle\log(T+\varepsilon I)e,e\rangle
 -\langle\log(B+\varepsilon I)e,e\rangle.
\]
Indeed, at the upper endpoint $R$ both logarithmic moments lie
between $\log R$ and $\log(R+\|B\|)$. The integrand is continuous
and nonnegative. Hence the difference tends to zero as
$\varepsilon\to0^+$ if and only if $(B+tI)^{-1}e=y$ for every $t>0$.
This is equivalent to $(B+tI)^{-1}e\in F$ for every $t>0$, since
any solution $u\in F$ of $(B+tI)u=e$ satisfies $(T+tI)u=e$ and
therefore equals $y$.

Suppose first that $C_n(f)=n\ell(f)$. Then $\ell(f)$ is finite
by Lemma~\ref{lem:toeplitz-coordinate}. Since $d_j(f)\ge\ell(f)$ for all
$j$, we have $d_0(f)=\ell(f)$. Taking $B=M_f$, $F=H^2$ and $e=e_0$
gives $(f+t)^{-1}\in H^2$ for every $t>0$. A real-valued function in
$H^2$ is constant almost everywhere. Hence $f$ is constant almost everywhere.

Suppose next that $2C_n(f)=\log D_{2n}(f)$. Each of the first $n$
diagonal inequalities for $N=2n$ is then an equality. Taking $B=A$,
$F=P_{2n}H^2$ and $e=e_0$ gives $(A+tI)^{-1}e_0\in F$ for all $t>0$.
Expanding the resolvent in powers of $1/t$ for $t>\|A\|$ and
projecting onto $F^\perp$ gives $A^je_0\in F$ for all $j\ge0$.
The span of these vectors is a nonzero finite-dimensional invariant
subspace of $A$. It contains an eigenvector $p$, necessarily an analytic
polynomial. If $Ap=\lambda p$, taking the inner product with $z^kp$
gives
\[
 \int_{\T}(f-\lambda)|p|^2\overline{z}^{\,k}\,dm=0,\qquad k\ge0.
\]
Since $(f-\lambda)|p|^2$ is real-valued, all its Fourier coefficients vanish.
Thus $f=\lambda$ almost everywhere.\qedhere

\end{proof}

\begin{proposition}\label{prop:toeplitz-limits}
For every $s\in\Sigma_k$, $k\ge1$, we have
\begin{equation}\label{eq:toeplitz-orbit}
  \Gamma_s(T(f))=\essinf_{\T}f.
\end{equation}
The infimum is attained if and only if $\essinf_{\T}f=0$ or $f$
is constant almost everywhere. The sequences $(d_j(f))_{j\ge0}$ and
$(\Delta_{P_n/n}(T(f)))_{n\ge1}$ are nonincreasing and satisfy
\begin{equation}\label{eq:toeplitz-limit}
    d_j(f)\to\ell(f)\quad{\rm and}\quad\Delta_{P_n/n}(T(f))\to e^{\ell(f)}.
\end{equation}
\end{proposition}

\begin{proof}
Let $c=\essinf_{\T}f$. Since $A\ge cI$, we have $\Gamma_s(A)\ge c$.
Given $\delta>0$, choose a Lebesgue point $\zeta$ of $f$ with
$f(\zeta)<c+\delta$. For $g(z)=N^{-1/2}\sum_{j=0}^{N-1}(\bar\zeta z)^j$,
$|g|^2$ is the Fej\'er kernel centered at $\zeta$. Hence
$\langle Ag,g\rangle\to f(\zeta)$ as $N\to\infty$. Choose $N$ so that
$\langle Ag,g\rangle<c+\delta$. The polynomials
$g,z^Ng,\ldots,z^{(k-1)N}g$ are orthonormal and have the same modulus
on $\T$. For the corresponding state $\omega$ with weights $s$,
Proposition~\ref{prop:basic_state_props} gives
$$
    \Gamma_s(A)\le\Delta_\omega(A)\le\omega(A)<c+\delta.
$$
This proves \eqref{eq:toeplitz-orbit}.

If $c=0$, the infimum is attained by Proposition~\ref{prop:s_zero_locus}.
For a constant symbol every $\omega\in\mathfrak S_s(H^2)$ attains
the infimum. If $c>0$ and $f$
is nonconstant, Lemma~\ref{lem:toeplitz-coordinate} applied to $f-c$
gives $\ker(A-cI)=\{0\}$. By functional calculus,
$\log A-(\log c)I$ is positive and has zero kernel. Hence
$\langle\log A\,x,x\rangle>\log c$ for every unit vector $x$.
Taking the weighted average shows that $\Delta_\omega(A)>c$
for every $\omega\in\mathfrak S_s(H^2)$.

Let $S$ be the unilateral shift $(Sg)(z)=zg(z)$. Since $S^*AS=A$, Jensen's operator inequality gives
$$
    S^*\log(A+\varepsilon I)S\le\log\bigl(S^*(A+\varepsilon I)S\bigr)=\log(A+\varepsilon I).
$$
Taking the $j$th diagonal entry and letting $\varepsilon\to 0^+$
gives $d_{j+1}(f)\le d_j(f)$. Since $d_n(f)\le C_n(f)/n$, the
arithmetic means $C_n(f)/n$ and their exponentials
$\Delta_{P_n/n}(T(f))$ are also nonincreasing.

If $\ell(f)>-\infty$, the first Szeg\H{o} limit theorem in
\cite[Section~5.4, (5.29) and Notes, p.~138]{BS}
gives $D_k(f)/D_{k-1}(f)\to e^{\ell(f)}$, where $D_0(f)=1$.
Taking logarithms and arithmetic means yields
\[
 \frac1n\log D_n(f)
 =\frac1n\sum_{k=1}^n\log\frac{D_k(f)}{D_{k-1}(f)}
 \longrightarrow\ell(f).
\]

Thus \eqref{e:basic-bound} gives
$$
    \ell(f)\le\frac1n\sum_{j=0}^{n-1}d_j(f)\le\frac1n\log D_n(f)\to\ell(f).
$$
Since $(d_j(f))_{j\ge0}$ is nonincreasing, it has the same
limit as its arithmetic means.
If $\ell(f)=-\infty$, apply the result to $f+t$ for $t>0$.
By monotonicity, $\limsup_j d_j(f)\le\ell(f+t)$, which tends to
$-\infty$ as $t\to 0^+$. Indeed, apply the monotone convergence
theorem to $\log(\|f\|_\infty+1)-\log(f+t)$ for $0<t\le1$.
Exponentiating the arithmetic means proves the second assertion of \eqref{eq:toeplitz-limit}.
\end{proof}

The sequence $(\Delta_{P_n/n}(T(f)))_{n\ge1}$ need not be strictly decreasing. For $f(z)=|1-rz^2|^2$,
$0<r<1$, the closed spans of the even and odd powers of $z$ reduce $T(f)$.
In the bases $(e_{2j})_{j\ge0}$ and $(e_{2j+1})_{j\ge0}$, both restrictions
have the matrix of $T(|1-rz|^2)$. In particular,
$d_0(f)=d_1(f)$, so \eqref{e:toeplitz-d} gives
$\Delta_{P_1}(T(f))=\Delta_{P_2/2}(T(f))$.

If $f=\chi_E$ with $0<m(E)<1$, then $\Gamma_n(T(f))=0$
for every $n$ and the positive determinants $\Delta_{P_n/n}(T(f))$
tend to zero. An isolated zero need not make the limit vanish.

\begin{proposition}\label{prop:zero}
Let $f^{(r)}(z)=|1-rz|^2$, $0<r\le1$. Then $\ell(f^{(r)})=0$ and
\begin{equation}\label{e:prop:zero1}
    d_j(f^{(r)})=\frac{r^{2j+2}}{2(j+1)},\qquad
    C_n(f^{(r)})=\frac12\sum_{k=1}^{n}\frac{r^{2k}}k,\qquad
    D_n(f^{(r)})=\sum_{k=0}^n r^{2k}.
\end{equation}
In particular, for $f(z)=|1-z|^2$,
\begin{equation}\label{e:prop:zero2}
  C_n(f)=\frac12 H_n=\frac12\log n+\frac{\gamma_E}{2}+o(1)
  \quad{\rm and}\quad \log D_n(f)=\log(n+1),
\end{equation}
where $H_n=\sum_{k=1}^n1/k$ and $\gamma_E$ is Euler's constant.
\end{proposition}

\begin{proof}
We have $T(f^{(r)})=(1+r^2)I-r(S+S^*)$. Let
$U:H^2\to L^2((0,\pi),dt)$ be the unitary operator defined by
$$
    (Ue_j)(t)=\sqrt{2/\pi}\sin((j+1)t),\qquad j\ge0.
$$
The addition formula for the sine and $S^*e_0=0$ give $U(S+S^*)U^*=M_{2\cos t}$. Writing
$a_r(t)=1+r^2-2r\cos t$, we obtain
$$
    U\log(T(f^{(r)})+\varepsilon I)U^*=M_{\log(a_r+\varepsilon)}.
$$
For $r=1$, $\log a_1$ is integrable since $a_1(t)=4\sin^2(t/2)$. Taking diagonal entries and letting $\varepsilon\to 0^+$ by monotone convergence applied to $\log5-\log(a_r+\varepsilon)$ for $0<\varepsilon\le1$ gives
\begin{equation}\label{e:toeplitz-sine}
    d_j(f^{(r)})=\frac1\pi\int_0^\pi\log a_r(t) \bigl(1-\cos(2(j+1)t)\bigr)\,dt.
\end{equation}
For $r<1$, the uniformly convergent expansion
$$
    \log a_r(t)=-2\sum_{k=1}^\infty\frac{r^k}{k}\cos(kt)
$$
has mean zero. By orthogonality, only the term $k=2(j+1)$ contributes to \eqref{e:toeplitz-sine}, giving $d_j(f^{(r)})=r^{2j+2}/(2j+2)$. For $1/2\le r\le1$ and $0<t<\pi$,
$$
    \sin^2(t/2)\le(1-r)^2+4r\sin^2(t/2)=a_r(t)\le4.
$$
Thus $|\log a_r(t)|\le\log4+2|\log\sin(t/2)|$. By dominated
convergence, $\log a_r\to\log a_1$ in $L^1(0,\pi)$ as $r\to1^-$.
Hence $\ell(f^{(1)})=0$, and \eqref{e:toeplitz-sine} gives the same
formula for $d_j(f^{(r)})$ at $r=1$. Summing over $j=0,\ldots,n-1$
gives the formula for $C_n(f^{(r)})$.

Write $D_n=D_n(f^{(r)})$. Expanding the tridiagonal determinant along
the last row gives $D_n=(1+r^2)D_{n-1}-r^2D_{n-2}$ for $n\ge2$,
with $D_0=1$ and $D_1=1+r^2$. This recurrence gives the last identity
in \eqref{e:prop:zero1}. Equation~\eqref{e:prop:zero2} follows from
the asymptotic formula for $H_n$.
\end{proof}

\begin{mainthmB}\label{main:B}\MainB\end{mainthmB}

\begin{proof}[Proof of Theorem~\ref{main:B}]
Lemma~\ref{lem:toeplitz-coordinate} gives $\Delta_p(T(f))>0$
for every analytic polynomial $p$ of norm one. By \eqref{e:toeplitz-d},
$C_n(f)$ is finite and hence $\Delta_{P_n/n}(T(f))>0$ for every $n$.
Propositions~\ref{prop:toeplitz-comparison} and~\ref{prop:toeplitz-limits}
give all the remaining assertions except the sharpness of the factor
$1/2$ in \eqref{e:half-bound}.

Fix $n\ge1$ and let $f^{(r)}(z)=|1-rz|^2$, $0<r<1$.
By Proposition~\ref{prop:zero}, $\ell(f^{(r)})=0$ and, as $r\to0^+$,
\[
 C_n(f^{(r)})=\tfrac12 r^2+O(r^4),\qquad
 \log D_{2n}(f^{(r)})=r^2+O(r^4).
\]
Thus $C_n(f^{(r)})/\log D_{2n}(f^{(r)})$ tends to $1/2$.
This proves sharpness in \eqref{e:half-bound} for each $n$, even
for smooth strictly positive symbols converging uniformly to one.\qedhere
\end{proof}

For $0<r<1$, Proposition~\ref{prop:zero} implies that
$$
    \lim_{n\to\infty} C_n(f^{(r)})=-\frac12\log(1-r^2)
    =\frac12\lim_{n\to\infty}\log D_n(f^{(r)}).
$$
When $r=1$, the difference $C_n(f^{(1)})-\frac12\log D_n(f^{(1)})$ tends to $\gamma_E/2$.

In both cases $\ell(f^{(r)})=0$. For a general symbol $f$ with
$V=\log f\in L^1(\T)$, we have $V_0=\ell(f)$. The next theorem
gives the common limit of $C_n(f)-nV_0$ and $\log D_n(f)-C_n(f)$.

\begin{mainthmC}\label{main:C}
\MainC
\end{mainthmC}

We first give a formula for $C_n(f)-n\ell(f)$ for each $n$. For $t>0$
write $v=-\log(f+t)$ and define
\[
 h_t(z)=\exp\left(\frac{v_0}{2}+\sum_{k=1}^\infty v_kz^k\right)
       =\sum_{k=0}^\infty h_{t,k}z^k,\qquad |z|<1 .
\]
Since $\log|h_t|^2$ is the Poisson integral of $v$, both $h_t$ and
$1/h_t$ are bounded and analytic on the unit disc, and
$|h_t|^2=(f+t)^{-1}$ almost everywhere on $\T$.

\begin{lemma}\label{lem:finite-log-difference}
Under the assumptions of Theorem~\ref{main:C}, for every $n\ge1$,
\begin{equation}\label{eq:finite-log-difference}
 C_n(f)-n\ell(f)=\int_0^\infty\sum_{k=1}^\infty
                      \min\{k,n\}|h_{t,k}|^2\,dt .
\end{equation}
In particular, $C_n(f)-n\ell(f)$ is nondecreasing in $n$.
\end{lemma}

\begin{proof}
For a bounded analytic function $h$ let $M_h$ denote multiplication by
$h$ on $H^2$. Since $|1/h_t|^2=f+t$ almost everywhere, the factorization
in \cite[(1.8)--(1.12)]{SY} with $\lambda=-t$ takes the form
\[
 T(f)+tI=M_{1/h_t}^*M_{1/h_t},\qquad
 (T(f)+tI)^{-1}=M_{h_t}M_{h_t}^*.
\]
Thus
\[
 \langle(T(f)+tI)^{-1}e_j,e_j\rangle
   =\|M_{h_t}^*e_j\|^2=\sum_{k=0}^j|h_{t,k}|^2,
 \qquad
 \int_{\T}\frac{dm}{f+t}=\sum_{k=0}^\infty|h_{t,k}|^2.
\]
For $t>0$, the expressions on the left are the derivatives of
$d_j(f+t)$ and $\ell(f+t)$, respectively. Subtracting gives
\[
 \frac{d}{dt}\bigl(d_j(f+t)-\ell(f+t)\bigr)
 =-\sum_{k>j}|h_{t,k}|^2.
\]
As $t\to\infty$, the difference tends to zero since both terms lie
between $\log t$ and $\log(t+\|f\|_\infty)$. As $t\to0^+$,
$d_j(f+t)$ tends to $d_j(f)$ by definition, and $\ell(f+t)$ tends
to $\ell(f)$ by monotone convergence. Integrating over
$[\varepsilon,R]$ and then taking the two limits, we obtain
\[
 d_j(f)-\ell(f)=\int_0^\infty\sum_{k>j}|h_{t,k}|^2\,dt .
\]
In the sum over $0\le j<n$, the term $|h_{t,k}|^2$ occurs
$\min\{k,n\}$ times. This proves \eqref{eq:finite-log-difference}.
\end{proof}

\begin{proof}[Proof of Theorem~\ref{main:C}]
By \eqref{eq:finite-log-difference} and monotone convergence,
\[
 \lim_{n\to\infty}\bigl(C_n(f)-nV_0\bigr)
   =\int_0^\infty\sum_{k=1}^\infty k|h_{t,k}|^2\,dt .
\]
To evaluate the inner sum we use Carleson's formula for the
Dirichlet integral of an outer function \cite{Carleson1960} (see
also \cite[p.~77, (25)]{EFKR}). We prove the formula for $h_t$,
allowing the Dirichlet integral to be infinite.

For real-valued functions $u,v$ on $\T$, put $\delta u=u(z)-u(w)$,
$\delta v=v(z)-v(w)$ and write
\[
 E(u,v)=\int_{\T}\int_{\T}
 \frac{\delta u\,\delta v}{|z-w|^2}\,dm(z)\,dm(w)
\]
whenever the integral is defined. For real-valued $u\in L^2(\T)$, substituting
$z=\zeta w$ and applying Parseval's identity in $w$ gives
\begin{equation}\label{eq:circle-energy}
 E(u,u)=\sum_{k\in\Z}|u_k|^2
       \int_{\T}\frac{|1-\zeta^k|^2}{|1-\zeta|^2}\,dm(\zeta)
       =\sum_{k\in\Z}|k||u_k|^2 .
\end{equation}
Fix $t>0$ and let $v^{(r)}$ be the Poisson integral of $v=-\log(f+t)$
on the circle of radius $0<r<1$, regarded as a function on $\T$.
Since $|h_t(rz)|^2=e^{v^{(r)}(z)}$ and the $k$th Fourier coefficient
of $r\partial_r v^{(r)}$ is $|k|r^{|k|}v_k$, polarization of
\eqref{eq:circle-energy} gives
\begin{align*}
 2\sum_{k=1}^\infty k r^{2k}|h_{t,k}|^2
 &=r\frac{d}{dr}\int_{\T} e^{v^{(r)}}\,dm
   =\int_{\T}e^{v^{(r)}}r\partial_r v^{(r)}\,dm
   = E(e^{v^{(r)}},v^{(r)}).
\end{align*}
If $E(v,v)<\infty$, then
\[
 E(v^{(r)}-v,v^{(r)}-v)=\sum_{k\in\Z}|k|(1-r^{|k|})^2|v_k|^2
 \longrightarrow0\quad\text{as }r\to1^- .
\]
Hence $\delta v^{(r)}/|z-w|$ converges to $\delta v/|z-w|$ in $L^2(\T^2)$
and the squares converge in $L^1(\T^2)$. In the identity
\[
 \delta(e^{v^{(r)}})\,\delta v^{(r)}
 =|\delta v^{(r)}|^2\int_0^1 e^{(1-s)v^{(r)}(w)+sv^{(r)}(z)}\,ds
\]
the integral is bounded by $e^{\|v\|_\infty}$ and converges almost
everywhere to the corresponding integral for $v$. Thus
$E(e^{v^{(r)}},v^{(r)})$ tends to $E(e^v,v)$. If $E(v,v)=\infty$, the integral
in $s$ is bounded below by $e^{-\|v\|_\infty}$ and
\eqref{eq:circle-energy} gives $\lim_{r\to1^-} E(v^{(r)},v^{(r)})=\infty$.
In this case $E(e^v,v)=\infty$ as well. In either case,
\[
 2\sum_{k=1}^\infty k|h_{t,k}|^2=E(e^v,v).
\]

Since $\partial_t v=-e^v$, we have
$\partial_t|\delta v|^2=-2\delta(e^v)\,\delta v$.
For almost every pair $(z,w)$ the difference $\delta v$ tends to
$-\delta V$ as $t\to0^+$ and to zero as $t\to\infty$. Consequently
\[
 \int_0^\infty\delta(e^v)\,\delta v\,dt=\frac12|\delta V|^2.
\]
The integrand is nonnegative. By Tonelli's theorem,
\[
 \int_0^\infty\sum_{k=1}^\infty k|h_{t,k}|^2\,dt
   =\tfrac14 E(V,V)=\frac12\sum_{k=1}^\infty k|V_k|^2 .
\]
If $V\in L^2(\T)$, the last equality follows from
\eqref{eq:circle-energy} since $V$ is real-valued. If $E(V,V)<\infty$,
choose $w$ such that $V(w)$ is finite and the integral with respect
to $z$ is finite. Since $|z-w|\le2$, we have $V-V(w)\in L^2(\T)$
and hence $V\in L^2(\T)$. Convergence of the series also implies
$V\in L^2(\T)$ by the Riesz--Fischer theorem and uniqueness of
Fourier coefficients in $L^1(\T)$. Thus if
$V\in L^1(\T)\setminus L^2(\T)$, both sides are infinite.
This proves the first limit.

Write $L=\tfrac12\sum_{k\ge1} k|V_k|^2$. If $L<\infty$,
Ibragimov's strong Szeg\H{o} limit theorem
\cite[Theorem~1.1, (1.5)]{SimonStrong} gives
\[
 \lim_{n\to\infty}\bigl(\log D_n(f)-nV_0\bigr)=2L
\]
since $V,e^V\in L^1(\T)$. The determinant of order $n$ is denoted by
$D_{n-1}$ in \cite{SimonStrong}. Subtracting the first limit proves
the second one in this case.

Suppose that $L=\infty$. Put $C_0(f)=0$ and write
$a_{n,j}=\langle\log T_n(f)e_j,e_j\rangle$ for $0\le j<n$.
As in the proof of Proposition~\ref{prop:toeplitz-comparison}, we have
$a_{n,j}\ge d_j(f)$ and $a_{n,n-1-j}=a_{n,j}$. Thus, for fixed $k\ge1$
and $n\ge k$,
\begin{align*}
 \log D_n(f)-C_n(f)
 &=\sum_{j=0}^{n-1}\bigl(a_{n,j}-d_j(f)\bigr)\\
 &\ge\sum_{j=n-k}^{n-1}\bigl(a_{n,j}-d_j(f)\bigr)\\
 &=\sum_{j=0}^{k-1}a_{n,j}-\bigl(C_n(f)-C_{n-k}(f)\bigr)\\
 &\ge C_k(f)-\bigl(C_n(f)-C_{n-k}(f)\bigr).
\end{align*}
By Proposition~\ref{prop:toeplitz-limits}, $d_j(f)$ tends to $V_0$,
so $C_n(f)-C_{n-k}(f)$ tends to $kV_0$. It follows that
\[
 \liminf_{n\to\infty}\bigl(\log D_n(f)-C_n(f)\bigr)
 \ge C_k(f)-kV_0.
\]
Letting $k$ tend to infinity and using the first limit completes the proof.
\end{proof}

Under the assumptions of Theorem~\ref{main:C}, put
$G=e^{V_0}$, $M_n=\Delta_{P_n/n}(T(f))$ and $N_n=D_n(f)^{1/n}$.
Both sequences tend to $G>0$. Theorem~\ref{main:C} and the mean
value theorem for the exponential function give
\[
 \lim_{n\to\infty} n(M_n-G)
 =\lim_{n\to\infty} n(N_n-M_n)
 =\frac{G}{2}\sum_{k=1}^\infty k|V_k|^2 .
\]
In particular, if the series is finite and positive, then
$\lim_{n\to\infty}(M_n-G)/(N_n-G)=1/2$.

\begin{remark}

Under the assumptions of Theorem~\ref{main:C}, suppose that
$E(f,f)<\infty$. Then Widom's trace formula
\cite[Theorem~1(a) and Proposition~1]{Widom}
(see also \cite[Proposition~1.1]{Sobolev}) gives
\begin{equation}\label{e:toeplitz-smooth}
 \lim_{n\to\infty}\bigl(C_n(f)-nV_0\bigr)
 =\frac12\sum_{k=1}^\infty k|V_k|^2.
\end{equation}
The extra hypothesis holds whenever the series converges, since
$|f(z)-f(w)|\le\|f\|_\infty|V(z)-V(w)|$ almost everywhere.

For $t>0$ put $V_t=\log(f+t)$. We have $E(f+t,f+t)=E(f,f)$,
and $\log$ is analytic near $[t,\|f\|_\infty+t]$. With
$z=(x-i)/(x+i)$ and $w=(y-i)/(y+i)$, the unitary map
$u\mapsto u(z)/(\sqrt{\pi}(x+i))$ carries $H^2(\T)$ onto the Hardy
space of the upper half-plane, and
\[
 \frac{dm(z)\,dm(w)}{|z-w|^2}=\frac{dx\,dy}{4\pi^2(x-y)^2}.
\]
Reflection interchanges the half-planes without changing the double
integral. For $a,b>0$, Widom's scalar integral for the logarithm is
$\tfrac12(\log a-\log b)^2$ \cite[pp.~281--282]{Widom}.
Thus the factor $1/(8\pi^2)$ in the trace formula gives
\[
 \sup_{n\ge1}\bigl(C_n(f+t)-n\ell(f+t)\bigr)
 =\Tr\bigl(\log(T(f)+tI)-T(V_t)\bigr)=\tfrac14 E(V_t,V_t).
\]
Here the first equality follows by summing the diagonal entries
in the monomial basis. The operator is of trace class by Widom's
formula and is positive by \eqref{e:toeplitz-jensen}.

For each $n$, the proof of Lemma~\ref{lem:finite-log-difference}
shows that $C_n(f+t)-n\ell(f+t)$ increases to $C_n(f)-nV_0$
as $t\to0^+$. Also $|V_t(z)-V_t(w)|$ increases to $|V(z)-V(w)|$
almost everywhere. Interchanging the suprema over $n$ and $t$ and
using monotone convergence, we obtain
\[
 \lim_{n\to\infty}\bigl(C_n(f)-nV_0\bigr)
 =\sup_{t>0}\tfrac14 E(V_t,V_t)=\tfrac14 E(V,V).
\]
The Fourier representation in the proof of Theorem~\ref{main:C}
gives \eqref{e:toeplitz-smooth}.

\end{remark}

\begin{remark}
Now let $f=e^V$ with real-valued $V\in C^\infty(\T)$ and
$f(\overline z)=f(z)$ on $\T$. Then the series on the right of
\eqref{e:toeplitz-smooth} is the mutual information between the past
and the future of a real stationary Gaussian sequence with spectral
density $f$ \cite[Theorem~1(2), (1), p.~311]{Li}.
For two adjacent blocks of $n$ terms of this sequence, the Gaussian
entropy formula gives the mutual information
$\tfrac12\log(D_n(f)^2/D_{2n}(f))$.
By the strong Szeg\H{o} limit theorem~\cite[Theorem~5.2]{BS}, this
tends to the series in \eqref{e:toeplitz-smooth}.
\end{remark}

The estimate \eqref{e:half-bound} applies to bounded positive
symbols with jump discontinuities and integrable logarithm.
For Fisher--Hartwig symbols with zeros and no jumps it gives an upper
bound of order $\log n$. Consider
$$
    f(z)=e^{W(z)}\prod_{k=1}^{p}|z-z_k|^{2\alpha_k},
$$
where $W\in C^\infty(\T)$ is real-valued, the $z_k\in\T$ are distinct, and
$\alpha_k>0$. Since $\int_{\T}\log|z-z_k|\,dm(z)=0$ for every $k$,
we have $\ell(f)={(\log f)_0=W_0}$. Ehrhardt's formula
\cite[Theorem~1.1, (1.12)]{DIK}, with all jump parameters equal to zero, gives
$$
    \log D_N(f)=NW_0+\left(\sum_{k=1}^p\alpha_k^2\right)\log N+O(1).
$$
Taking $N=2n$ and using \eqref{e:half-bound}, we obtain
$$
 0\le C_n(f)-nW_0\le\frac12\left(\sum_{k=1}^p\alpha_k^2\right)\log n+O(1).
$$
Since $\log f\in L^1(\T)$, Theorem~\ref{main:C} shows that
$C_n(f)-nW_0$ and $\log D_n(f)-C_n(f)$ have the same limit.
Their sum is $\log D_n(f)-nW_0$, which tends to $+\infty$ for
$p\ge1$. Thus both differences tend to $+\infty$.
For $f(z)=|1-z|^2$, Proposition~\ref{prop:zero} gives a finite
limit after subtraction of the logarithmic term. Does
$$
    C_n(f)-nW_0-\frac12\left(\sum_{k=1}^p\alpha_k^2\right)\log n
$$
have a finite limit for every symbol of the above form?

\section{State determinants of Levi operators}\label{sec:levi}

For a bounded positive operator $A$, the quadratic function
$q_A(z)=\langle Az,z\rangle$ has Levi operator $A$ at every point.
Taking $A=T(|1-z|^2)$ gives a maximal plurisubharmonic function
whose restriction to every finite-dimensional complex affine subspace
is strictly plurisubharmonic.

Throughout this section $H$ is a nonzero complex Hilbert space and
$\Omega\subseteq H$ is open. We write $C^2(\Omega)$ for the space of
real-valued functions on $\Omega$ that are twice continuously
Fr\'echet differentiable on the underlying real Hilbert space.
For background on holomorphy and plurisubharmonicity in Banach spaces,
see Dineen~\cite{Dineen} and Mujica~\cite[Chapter~VIII]{M}.

We write $\PSH{\Omega}$ for the class of plurisubharmonic functions
on $\Omega$. A real-valued upper semicontinuous function $u$ on
$\Omega$ is plurisubharmonic if and only if $u|_{L\cap\Omega}$ is
subharmonic for every complex affine line $L$ meeting $\Omega$.
For $f\in C^2(\Omega)$, the Levi form
$D'D''f(a)$ is a bounded Hermitian sesquilinear form. We denote its
representing operator by $L_f(a)$, as in~\cite[Section~3]{AhagCzyzPeralaVirtanen2026}.

\begin{lemma}\label{lem:levi_form_operator}
Let $f\in C^2(\Omega)$. For every $a\in\Omega$ there is a unique
bounded self-adjoint operator $L_f(a)\in\mathcal B(H)$ such that
\[
D'D''f(a)(h,k)=\langle L_f(a)h,k\rangle,
\qquad h,k\in H.
\]
Moreover,
\[
f\in\PSH{\Omega}
\qquad\Longleftrightarrow\qquad
L_f(a)\ge0\quad\text{for every }a\in\Omega.
\]
\end{lemma}

\begin{proof}
The Riesz representation theorem gives a unique bounded operator
$L_f(a)$, which is self-adjoint since the Levi form is Hermitian.
For the Laplacian in the variable $\zeta\in\C$ we have
\[
 \left.\Delta_\zeta f(a+\zeta h)\right|_{\zeta=0}
 =4\langle L_f(a)h,h\rangle.
\]
The equivalence follows from the Laplacian criterion for
subharmonicity on each complex line. See also
\cite[Theorem~3.2(9)]{AhagCzyzPeralaVirtanen2026}.
\end{proof}

By uniqueness in Lemma~\ref{lem:levi_form_operator},
\[
L_{f+g}(a)=L_f(a)+L_g(a),
\qquad
L_{cf}(a)=cL_f(a)
\]
for $f,g\in C^2(\Omega)$ and $c\in\RE$.

For $u\in\PSH{\Omega}\cap C^2(\Omega)$ and $a\in\Omega$, the
Fujii--Seo determinant density introduced in
\cite[Definition~4.2]{AhagCzyzPeralaVirtanen2026} is
\[
 \operatorname{FSD}(u)(a):=\inf_{\|x\|=1}\Delta_x(L_u(a)).
\]

\begin{definition}\label{def:levi_densities}
Let $u\in\PSH{\Omega}\cap C^2(\Omega)$.

If $\mathfrak S\subseteq S(\mathcal B(H))$ is nonempty, the \emph{state determinant density} of $u$ associated with $\mathfrak S$ is
\[
\operatorname{SDD}_{\mathfrak S}(u)(a):=\underline\Delta_{\mathfrak S}(L_u(a))
=\inf_{\omega\in \mathfrak S}\Delta_{\omega}(L_u(a)),
\qquad a\in \Omega.
\]
For a fixed state $\omega\in S(\mathcal B(H))$ we write
\[
\operatorname{SDD}_{\omega}(u)(a):=\Delta_{\omega}(L_u(a)).
\]
If $\rho$ is a density operator on $H$, we write
\[
\operatorname{SDD}_{\rho}(u)(a):=\operatorname{SDD}_{\omega_\rho}(u)(a),
\qquad
\omega_\rho(T)=\Tr(\rho T).
\]
If $s\in \Sigma_m$ and $\dim H\ge m$, the \emph{$s$-determinant density} is
\[
\operatorname{SDD}_{s}(u)(a):=\Gamma_s(L_u(a)),
\]
and, in the equal-weight case,
\[
\operatorname{SDD}_{m}(u)(a):=\Gamma_m(L_u(a)).
\]

If $H$ is infinite-dimensional and $\pi_{\mathcal K(H)}:\mathcal B(H)\to\mathcal B(H)/\mathcal K(H)$ is the Calkin quotient map, the \emph{essential state determinant density} is
\[
\operatorname{ESDD}(u)(a)
:=\underline\Delta_{\mathcal K(H)}(L_u(a))
=
\inf_{\omega\in S(\mathcal B(H)/\mathcal K(H))}
\Delta_\omega\bigl(\pi_{\mathcal K(H)}(L_u(a))\bigr).
\]
\end{definition}

Since $L_u(a)\ge0$, Definition~\ref{def:state_det} applies even when
$L_u(a)$ is not invertible.

\begin{example}\label{ex:levi_densities}
Let $u\in\PSH{\Omega}\cap C^2(\Omega)$ and $a\in\Omega$.
\begin{enumerate}\itemsep2mm
\item If
\[
\rho=\sum_{j=1}^{N_{\rho}} s_j P_{x_j},
\qquad N_\rho\in\N\cup\{\infty\},
\]
is the spectral decomposition of a density operator on $H$
with the zero eigenvalue omitted, where $(x_j)$ is orthonormal,
$s_j>0$, $\sum_j s_j=1$ and the series converges in trace norm,
then Proposition~\ref{prop:normal_average} gives
\[
\log \operatorname{SDD}_{\rho}(u)(a)
=
\sum_{j=1}^{N_{\rho}} s_j\log\Delta_{x_j}(L_u(a)).
\]
Equivalently,
\[
\operatorname{SDD}_{\rho}(u)(a)
=
\exp\!\left(\sum_{j=1}^{N_{\rho}} s_j\log\Delta_{x_j}(L_u(a))\right),
\]
where the density vanishes precisely when the sum in the exponent is $-\infty$.
For example, on $\ell^2$ take $u(z)=\sum_{j\ge1}e^{-j^2}|z_j|^2$,
$x_j=e_j$ and $s_j=c/j^2$, where $c^{-1}=\sum_{j\ge1}j^{-2}$.
By Example~\ref{ex:quadratic_levi_model} below,
$\Delta_{e_j}(L_u(a))=e^{-j^2}>0$ for every $j$, but
$s_j\log\Delta_{e_j}(L_u(a))=-c$ for every $j$. Thus the sum is $-\infty$.

\item If $s\in\Sigma_m$ and $\dim H\ge m$, then $\operatorname{SDD}_s(u)$ is the determinant density associated with the family $\mathfrak S_s(H)$ of finite-rank states. In fact,
\[
 \operatorname{SDD}_s(u)(a)
 =\inf_{\mathbf x}\prod_{\{j:\,s_j>0\}}\Delta_{x_j}(L_u(a))^{s_j},
\]
where $\mathbf x$ ranges over the orthonormal $m$-tuples in $H$.
This follows from \textup{(1)} with $\rho=\rho_{s,\mathbf x}$.\hfill{$\Box$}
\end{enumerate}
\end{example}

\begin{corollary}\label{cor:full_state_equals_fsd}
Let $u\in \PSH{\Omega}\cap C^2(\Omega)$. Then for every $a\in\Omega$,
\[
\inf_{\omega\in S(\mathcal B(H))}\Delta_{\omega}(L_u(a))
=
\inf_{\omega\in S_{\mathrm n}(\mathcal B(H))}\Delta_{\omega}(L_u(a))
=
\inf_{\|x\|=1}\Delta_x(L_u(a))
=
\inf\sigma(L_u(a)).
\]
The three infima equal the Fujii--Seo determinant density
$\operatorname{FSD}(u)(a)$ defined in \cite{AhagCzyzPeralaVirtanen2026}.
If $H$ is infinite-dimensional, then
\[
 \operatorname{ESDD}(u)(a)
 =\inf\sigma_{\mathcal B(H)/\mathcal K(H)}
     \bigl(\pi_{\mathcal K(H)}(L_u(a))\bigr)
 =\inf\sigma_{\mathrm{ess}}(L_u(a)).
\]
\end{corollary}

\begin{proof}
Apply Proposition~\ref{prop:full_state_env} to the positive operator $L_u(a)$.
The last assertion follows from Proposition~\ref{prop:quotient_infimum}
with the ideal $\mathcal K(H)$.
\end{proof}

\begin{corollary}\label{cor:finite_rank_zero_locus}
Let $u\in\PSH{\Omega}\cap C^2(\Omega)$, let $a\in\Omega$, and let
$s\in\Sigma_m$ with $\dim H\ge m$. Then
\[
\operatorname{SDD}_s(u)(a)=0
\qquad\Longleftrightarrow\qquad
\operatorname{FSD}(u)(a)=0.
\]
Both conditions hold exactly when
$\inf\sigma(L_u(a))=0$. Thus $\operatorname{SDD}_s(u)$ has the same zero
set as the envelopes over all states, normal states and vector states in
Corollary~\ref{cor:full_state_equals_fsd}.

If $H$ is infinite-dimensional and $L_u(a)\in\mathcal K(H)$, then
\[
\operatorname{SDD}_t(u)(a)=0
\]
for every $k\geq1$ and every $t\in\Sigma_k$, and
\[
\operatorname{ESDD}(u)(a)=0.
\]
\end{corollary}

\begin{proof}
The equivalence follows from Proposition~\ref{prop:s_zero_locus} applied to
$A=L_u(a)$. If $H$ is infinite-dimensional and $L_u(a)$ is compact, then
$0\in\sigma(L_u(a))$, so $\operatorname{SDD}_t(u)(a)=0$ for every
$k\ge1$ and every $t\in\Sigma_k$. Moreover,
\[
\pi_{\mathcal K(H)}(L_u(a))=0
\]
in the Calkin algebra, and Proposition~\ref{prop:quotient_infimum} gives
\[
\operatorname{ESDD}(u)(a)
=\inf\sigma_{\mathcal B(H)/\mathcal K(H)}(0)=0.
\]
\end{proof}

\begin{remark}\label{rem:maximality_consequences}
We use maximality in the sense of
\cite[Definitions~3.1 and~4.1]{AhagCzyzPeralaVirtanen2026}.
A plurisubharmonic function $u$ on $\Omega$ is maximal if, for
every bounded open set $G$ with $\overline G\subseteq\Omega$ and every
plurisubharmonic function $v\colon G\to[-\infty,+\infty)$
that is not identically $-\infty$ on any component of $G$, the
boundary inequalities
\[
 \limsup_{G\ni z\to\xi}v(z)\le u(\xi)
 \qquad(\xi\in\partial G)
\]
imply $v\le u$ on $G$. Local maximality means maximality on a
neighborhood of each point.

Let $u\in \PSH{\Omega}\cap C^2(\Omega)$ and fix
$s\in\Sigma_m$ with $\dim H\geq m$.
By Corollaries~\ref{cor:full_state_equals_fsd} and~\ref{cor:finite_rank_zero_locus},
$\operatorname{SDD}_s(u)\equiv0$ if and only if
$\inf\sigma(L_u(a))=0$ for every $a\in\Omega$. Hence
\cite[Corollary~4.5]{AhagCzyzPeralaVirtanen2026} gives
\[
u\text{ is locally maximal in }\Omega
\quad\Longleftrightarrow\quad
\operatorname{SDD}_s(u)\equiv0.
\]
The same equivalence holds for the envelopes over all states, normal
states and vector states. If, in addition, $u$ is bounded above and below
on $\overline G$ for every bounded open set $G$ with
$\overline G\subseteq\Omega$, these conditions are equivalent to maximality
in $\Omega$ by \cite[Theorem~4.4]{AhagCzyzPeralaVirtanen2026}.

If $H$ is infinite-dimensional, the identity
$\operatorname{ESDD}(u)(a)=\inf\sigma_{\mathrm{ess}}(L_u(a))$
shows that $\operatorname{ESDD}(u)\equiv0$ is equivalent to
$0\in\sigma_{\mathrm{ess}}(L_u(a))$ at every point.
By \cite[Corollary~4.7(2)]{AhagCzyzPeralaVirtanen2026},
$\operatorname{ESDD}(u)\equiv0$ implies that $u$ is maximal in $\Omega$
without any boundedness assumption on $u$.
The converse fails. For a rank-one orthogonal projection $P$,
the function
\[
q(z)=\langle(I-P)z,z\rangle,\qquad z\in H,
\]
has constant Levi operator $I-P$ and is maximal by
\cite[Corollary~4.10]{AhagCzyzPeralaVirtanen2026}, whereas
$\operatorname{ESDD}(q)\equiv1$. For every choice of weights $s$,
$\operatorname{SDD}_s(q)\equiv0$. Yet for any unit vector
$x\in(\operatorname{ran}P)^\perp$, $\operatorname{SDD}_{\omega_x}(q)\equiv1$.
Thus a density associated with a single state need not vanish on a
maximal plurisubharmonic function.

Suppose now that $H$ is infinite-dimensional and $L_u(a)$ is
one-to-one for every $a\in\Omega$. Then local maximality, maximality
and the condition $\operatorname{ESDD}(u)\equiv0$ are equivalent.
Indeed, local maximality implies $0\in\sigma(L_u(a))$ at every point.
Since zero is not an eigenvalue, it belongs to
$\sigma_{\mathrm{ess}}(L_u(a))$. Hence $\operatorname{ESDD}(u)\equiv0$,
which implies maximality by
\cite[Corollary~4.7(2)]{AhagCzyzPeralaVirtanen2026}.
Finally, maximality implies local maximality by restriction.

\end{remark}

\begin{remark}\label{rem:levi_regularity}
If $u\in \PSH{\Omega}\cap C^2(\Omega)$, the map $a\mapsto L_u(a)$ is
continuous in the operator norm, since $L_u(a)$ depends continuously
and linearly on the second Fr\'echet derivative of $u$ at $a$. By
Corollary~\ref{cor:full_state_equals_fsd}, Proposition~\ref{prop:weighted_holder}
and the remark following Proposition~\ref{prop:s_zero_locus}, the envelopes over all
states, normal states and vector states, as well as each density
$\operatorname{SDD}_s(u)$, are continuous. In infinite dimensions the
essential state determinant density is also continuous. For a fixed state,
Proposition~\ref{prop:envelope_regularity} gives upper semicontinuity
everywhere and continuity wherever $L_u(a)$ is invertible.

For example, on $\C^2$ take $u(z)=|z_1+z_2^2|^2$.
The Levi form of $u$ satisfies
\[
\langle L_u(z)h,h\rangle=|h_1+2z_2h_2|^2.
\]
Thus $L_u(z)$ has rank one. At $z_2=0$, $e_1$ is an eigenvector with
eigenvalue one, so $\Delta_{e_1}(L_u(z))=1$. For $z_2\ne0$, $e_1$ has
nonzero projection onto the kernel, and the determinant is zero. Hence
\[
\operatorname{SDD}_{\omega_{e_1}}(u)(z)=
\begin{cases}
1,&z_2=0,\\
0,&z_2\ne0.
\end{cases}
\]
This density is discontinuous at every point with $z_2=0$ and fails the
submean inequality at the origin on the $z_2$-axis.
\end{remark}

\begin{proposition}\label{prop:levi_shift}
Let $u\in\PSH{\Omega}\cap C^2(\Omega)$ and let $q\in C^2(\Omega)$
satisfy $L_q(a)\geq0$ for every $a\in\Omega$. Then
$u+q\in\PSH{\Omega}\cap C^2(\Omega)$. For every nonempty
$\mathfrak S\subseteq S(\mathcal B(H))$ and every $a\in\Omega$,
\begin{align*}
 \operatorname{SDD}_{\mathfrak S}(u+q)(a)
 &\geq
 \operatorname{SDD}_{\mathfrak S}(u)(a)+
 \operatorname{SDD}_{\mathfrak S}(q)(a)\\
 &\geq
 \operatorname{SDD}_{\mathfrak S}(u)(a)+
 \inf\sigma(L_q(a)).
\end{align*}
The same inequalities hold for each $s$-determinant density
$\operatorname{SDD}_s$. If $H$ is infinite-dimensional, then
\begin{align*}
 \operatorname{ESDD}(u+q)(a)
 &\geq
 \operatorname{ESDD}(u)(a)+\operatorname{ESDD}(q)(a)\\
 &{=}
 \operatorname{ESDD}(u)(a)+
 \inf\sigma_{\mathrm{ess}}(L_q(a)).
\end{align*}
In particular, adding $t\|\cdot\|^2$ to $u$ increases each of these
densities by at least $t$ for every $t\ge0$.
The increase is exactly $t$ for $\operatorname{FSD}$ and, in
infinite dimensions, for $\operatorname{ESDD}$.
\end{proposition}

\begin{proof}
The assumption on $L_q$ and Lemma~\ref{lem:levi_form_operator} give
$q\in\PSH{\Omega}$. Moreover,
\[
 L_{u+q}(a)=L_u(a)+L_q(a).
\]
Apply Proposition~\ref{prop:envelope_props} to the families of states
$\mathfrak S$ and $\mathfrak S_s(H)$. If $H$ is infinite-dimensional,
apply the same proposition to the full state space of the Calkin
algebra and the identity
\[
 \pi_{\mathcal K(H)}(L_{u+q}(a))
 =\pi_{\mathcal K(H)}(L_u(a))+
  \pi_{\mathcal K(H)}(L_q(a)).
\]
The lower bound for $\operatorname{SDD}_{\mathfrak S}(q)(a)$
follows from Proposition~\ref{prop:envelope_props}\textup{(4)}, and the
identity for $\operatorname{ESDD}(q)(a)$ follows from
Corollary~\ref{cor:full_state_equals_fsd}. Finally,
$L_{t\|\cdot\|^2}(a)=tI$. When $H$ is infinite-dimensional, its image
in the Calkin algebra is $t\pi_{\mathcal K(H)}(I)$.
Thus adding $t\|\cdot\|^2$ to $u$ translates the spectrum
of $L_u(a)$ by $t$ and, in infinite dimensions, translates its
essential spectrum by the same amount.
\end{proof}

\begin{proposition}\label{prop:levi_weighted_finite_dim_formula}\label{prop:levi_finite_dim_formula}
Let $H=\C^n$, $u\in\PSH{\Omega}\cap C^2(\Omega)$ and
$s=(s_1,\ldots,s_m)\in\Sigma_m$ with $m\le n$. For $a\in\Omega$,
write $\lambda_1\le\cdots\le\lambda_n$ for the eigenvalues of
$L_u(a)$, counted with multiplicity. Then
\[
 \operatorname{SDD}_s(u)(a)
 =\lim_{\varepsilon\to0^+}
 \exp\left(\sum_{j=1}^m s_j\log(\lambda_j+\varepsilon)\right)
 =\prod_{\{j:\,s_j>0\}}\lambda_j^{s_j}.
\]
For equal weights,
\[
 \operatorname{SDD}_m(u)(a)=(\lambda_1\cdots\lambda_m)^{1/m}.
\]
In particular, $\operatorname{SDD}_1(u)(a)=\lambda_1$ and
$\operatorname{SDD}_n(u)(a)=(\det L_u(a))^{1/n}$.
\end{proposition}

\begin{proof}
Apply Corollaries~\ref{cor:gamma_s_semidefinite} and~\ref{cor:gamma_m_finite_dim}
to $A=L_u(a)$.
\end{proof}

For the equation involving the smallest eigenvalue of the complex
Hessian, see Abja~\cite{A23}.

\begin{example}
The increase in Proposition~\ref{prop:levi_shift} can be strictly
greater than $t$ for a fixed state. On $\C^2$ take $u(z)=|z_2|^2$
and $\rho=I/2$. Then $\operatorname{SDD}_\rho=\operatorname{SDD}_2$
and the Levi operator of $u+t\|\cdot\|^2$ has eigenvalues $t$ and
$1+t$. Thus $\operatorname{SDD}_\rho(u)\equiv0$ and, for $t>0$,
\[
 \operatorname{SDD}_\rho(u+t\|\cdot\|^2)=\sqrt{t(1+t)}>t.
 \tag*{\hfill{$\Box$}}
\]
\end{example}

\begin{example}\label{ex:quadratic_levi_model}
Let $A\in\mathcal B(H)_+$ and define
\[
q_A(z):=\langle Az,z\rangle,
\qquad z\in H.
\]
Then $q_A\in \PSH{H}\cap C^2(H)$ and
\[
L_{q_A}(a)=A
\]
for every $a\in H$. Indeed, $q_A$ is a continuous quadratic
polynomial on the underlying real Hilbert space, so $q_A\in C^2(H)$.
For $a,h,k\in H$ and $z,w\in\C$,
\[
q_A(a+zh+wk)
=
\langle Aa+zAh+wAk,\,a+zh+wk\rangle.
\]
The coefficient of $z\overline w$ in this expression is $\langle Ah,k\rangle$. Hence
\[
D'D''q_A(a)(h,k)=\langle Ah,k\rangle
\qquad(h,k\in H),
\]
and therefore $L_{q_A}(a)=A$. Since $A\ge0$, Lemma~\ref{lem:levi_form_operator} gives $q_A\in\PSH{H}$.

Consequently, for $1\le m\le\dim H$ and $s\in\Sigma_m$ we have
\[
\operatorname{SDD}_s(q_A)(a)=\Gamma_s(A),
\qquad a\in H.
\]
If $H$ is infinite-dimensional and $A=P+M(I-P)$ as in
Example~\ref{ex:noncollapse_infinite_dim}, then
\[
\operatorname{SDD}_s(q_A)(a)=M^{1-s_1},
\qquad
\operatorname{SDD}_m(q_A)(a)=M^{(m-1)/m}
\]
for every $a\in H$. Moreover,
\[
\operatorname{ESDD}(q_A)(a)=M,
\qquad a\in H,
\]
because $\pi_{\mathcal K(H)}(P)=0$ and $\pi_{\mathcal K(H)}(A)=M\pi_{\mathcal K(H)}(I)$.
Since $M>1$, the sequence
$\bigl(\operatorname{SDD}_m(q_A)(a)\bigr)_{m\ge1}$ increases strictly
to $\operatorname{ESDD}(q_A)(a)$.
\hfill{$\Box$}
\end{example}

\begin{example}\label{ex:toeplitz-levi}
On $H^2(\T)$ consider the quadratic function
$$
  q(g)=\|(1-z)g\|_{H^2}^2.
$$
By Example~\ref{ex:quadratic_levi_model}, the Levi operator of $q$
is $A=T(|1-z|^2)$ at every point. For every nonzero $h\in H^2(\T)$,
$\langle Ah,h\rangle=\|(1-z)h\|_{H^2}^2>0$. Thus the restriction
of $q$ to every finite-dimensional complex affine subspace is strictly
plurisubharmonic. By Theorem~\ref{main:B} and Proposition~\ref{prop:s_zero_locus}, $\inf\sigma(A)=0$.
Hence $\operatorname{FSD}(q)\equiv0$ by
Corollary~\ref{cor:full_state_equals_fsd}. The bound
$0\le q(g)\le4\|g\|^2$ now gives maximality by
\cite[Theorem~4.4]{AhagCzyzPeralaVirtanen2026}.

For $n\ge1$, let $P_n$ be the orthogonal projection onto the span
of $1,z,\ldots,z^{n-1}$, as in Section~\ref{Toeplitz}.
By Theorem~\ref{main:B} and Proposition~\ref{prop:zero}, for every
$g\in H^2(\T)$ we have
$$
    \operatorname{SDD}_n(q)(g)=0
    \quad{\rm and}\quad\operatorname{SDD}_{P_n/n}(q)(g)
    =\exp\left(\frac{H_n}{2n}\right)>1.
$$
Since $H_n/n\to0$, the densities
$\operatorname{SDD}_{P_n/n}(q)$ tend to one.\hfill{$\Box$}
\end{example}

More generally, let $f\in L^\infty(\T)$ be nonnegative and nonzero,
with $\essinf_{\T}f=0$, and put
\[
 q_f(g)=\int_{\T}f|g|^2\,dm,\qquad g\in H^2(\T).
\]
Its Levi operator $T(f)$ is one-to-one by
Lemma~\ref{lem:toeplitz-coordinate}. By Theorem~\ref{main:B},
$\operatorname{SDD}_n(q_f)\equiv0$ for every $n\ge1$.
By Corollary~\ref{cor:finite_rank_zero_locus} and the remark following
it, $q_f$ is maximal and $\operatorname{ESDD}(q_f)\equiv0$.
For every $g\in H^2(\T)$, Theorem~\ref{main:B} also gives
\[
 \lim_{n\to\infty}\operatorname{SDD}_{P_n/n}(q_f)(g)
 =e^{\ell(f)}.
\]
For $f=\chi_E$ with $0<m(E)<1$, every term is positive although
the limit is zero.

\section*{Acknowledgments}
The first-named author was partially funded by the Swedish Research
Council under grant agreement no.~2025-05053 and by the Swedish Energy Agency
under project no.~P2025-04323. The second-named author was partially
funded by the National Science Centre, Poland, under the Weave-UNISONO
programme, grant no.~UMO-2025/07/Y/ST1/00146. The fourth-named author was
supported in part by the Engineering and Physical Sciences Research Council
(EPSRC) grant EP/Y008375/1 and the Research Council of Finland grant 375631.

\bibliographystyle{plain}
\bibliography{biblio}

\end{document}